\documentclass[11pt]{amsart}

\usepackage[margin=3cm]{geometry}
\usepackage{hyperref}
\usepackage{amsmath,bm}

\usepackage{mathrsfs}
\usepackage{mathtools}
\usepackage{geometry}
\usepackage{stmaryrd}
\usepackage{bbm}
\usepackage{hyperref}
\usepackage{color}

\hypersetup{allcolors = cyan,
anchorcolor=red,
    colorlinks=true,
    linkcolor=blue,
    urlcolor=cyan,
    pdfpagemode=FullScreen,
}

\RequirePackage{amsthm,amsmath,amsfonts,amssymb}
\RequirePackage[authoryear]{natbib}

\theoremstyle{plain}
\newtheorem{theorem}{Theorem}[section]
\newtheorem{lemma}[theorem]{Lemma}

\newtheorem{prop}[theorem]{Proposition}
\newtheorem{corollary}[theorem]{Corollary}

\theoremstyle{definition}

\newtheorem*{remark}{Remark}

\newcommand{\Var}{{\mathrm{Var}}}

\newcommand{\E}{\mathbb{E}}

\newcommand{\R}{\mathbb{R}}

\newcommand{\N}{\mathbb N}
\newcommand{\Z}{\mathbb Z}

\newcommand{\bbz}{\Z}
\newcommand{\bbr}{\R}

\newcommand{\Bc}{\mathcal{B}}
\newcommand{\Ec}{\mathcal{E}}
\newcommand{\Fc}{\mathcal{F}}

\newcommand{\Gc}{\mathcal{G}}

\newcommand{\Mcc}{\mathcal{M}}

\newcommand{\Wc}{\mathcal{W}}

\newcommand{\lp}{{\rm{L}}}

\newcommand{\PRM}{{\mathrm{PRM}}}
\newcommand{\Cov}{\mathrm{Cov}}
\newcommand{\disc}{{\mathrm{disc}}}

\newcommand{\Eb}{\mathbb{E}}

\newcommand{\Pb}{\mathbb{P}}

\newcommand{\Ind}{\mathbb{I}}

\newcommand{\SAS}{S\alpha S}

\newcommand{\SaS}{S\alpha S}

\newcommand{\eqd}{\stackrel{d}{=}}

\begin{document}

\title[The $\ell^p$ norms of stationary stable processes driven by
dissipative flows]{Limit Theory of $\ell^p$ Functionals of Stationary
  $\SAS$ Processes Driven by Dissipative Flows: the short memory regime}
\author{Filip Stojanovic, Gennady Samorodnitsky}
\address{School of Operations Research and Information Engineering\\
Cornell University}
\email{fs452@cornell.edu, gs18@cornell.edu}

\thanks{Samorodnitsky's research is partially supported by  AFOSR grant FA9550-26-1-B146 at Cornell University.}


\begin{abstract}
We prove functional limit theorems in the space $D([0,1])$ endowed with the $M_1$ topology for the $\ell^p$ functionals of stationary stable processes associated to dynamical systems with dissipative flows. We observe multiple phase transitions in the laws of the $\ell^p$ functionals governed by the relationship between the index of stability $\alpha$, the power $p$, and the decay rate of the kernels appearing in integral representations of these processes. The limit theorems we obtain all exhibit short-range dependence in the sense that the normalizing sequences and limiting processes match those that we see in functional limit theorems for i.i.d. sequences with the same marginal laws.
\end{abstract}

\dedicatory{Dedicated to the memory of Murad S. Taqqu}

\maketitle

\section{Introduction}
Let $X=\{X_n: n\in\Z\}$ be a discrete-time stationary stochastic
process. Does it have short memory or long memory?  Classically, one
would try to answer this question by looking at the second-order
characteristics of the process, such as the rate
of decay of the covariance function  or the behaviour of the power
spectrum near the origin. This point of view is now understood to be
less than fully satisfactory both because it does not apply to
processes with infinite variance and because even for finite variance
processes second-order characteristics may carry limited information
about the process (unless the latter is nearly Gaussian). A different
approach to distinguishing between processes with short-range dependence
and long-range dependence focuses on the degree to which the process
in question is qualitatively different from an i.i.d. sequence with
the same one-dimensional marginals as the process $X$. The difference
may be measured through the behaviour of appropriate functionals of the
process.

Let $Y=\{Y_n:n\in\Z\}$ be an i.i.d. sequence with
the same one-dimensional marginals as the process $X$, and let $F:
\bigcup_{n\in \N} \R^n \to \R$ be a  measurable functional. Suppose
that for some deterministic positive sequence $(a_n)$ we have
$a_n^{-1} F(Y_1,\ldots, Y_n)\Rightarrow W$ for some non-degenerate
random variable $W$ as $n\to\infty$. If $a_n^{-1} F(X_1,\ldots,
X_n)\Rightarrow cW$ for some constant $c\in (0,\infty)$, then we say
that $X$ exhibits short-range dependence with respect to $F$.
Conversely, if weak convergence of $F(X_1,\ldots, X_n)$ to a
non-degenerate limit requires a
normalization $b_n^{-1}$ with $(b_n)$ of a different order than
$(a_n)$, then we say
that $X$ exhibits long-range dependence with respect to $F$. Even
allowing $(b_n)$ to be of the same order as $(a_n)$ may qualify as as
long-range dependence as long as the weak limit is substantially
different from the i.i.d. limit $W$. Thus distinction between
processes with short memory and long memory can be viewed as a phase
transition in the space of laws of stationary processes with fixed
one-dimensional marginals. This point of view was introduced in
\cite{samorodnitsky:2004a}. Allowing the functional $F$ to
take values in a more interesting space, such as   $D([0,1])$
or $C([0,1])$ allows one to find even more informative distinctions
between short memory and long memory, by comparing the (often
self-similar) processes one obtains as weak limits. See \cite{samorodnitsky:2016} for a
detailed discussion. 

Given a family of stationary stochastic processes $X$, it is often
non-trivial to determine where in the space of the parameters
determining the law of the process the boundary between short-range
dependence and long-range dependence with respect to given functional
$F$ lies. A well-known example is that of stationary processes of the
form $\{ g(Z_n) : n\in\bbz\}$, where $\{Z_n, : n\in \bbz\}$ is
a stationary centered Gaussian process with a unit variance, and 
$g:\,\bbr\to \bbr$ is a measurable function with 
$\Eb[g(Z_0)^2 ]<\infty$. 
When the functional $F$ is the partial sum of the process, the boundary in
question can be stated in terms of the rate of decay of the covariance
function of the Gaussian process and the   Hermite rank of the
function $g$, as shown in the seminal works of \cite{taqqu:1975} and
\cite{dobrushin:major:1979}, among others.

The family of processes we will study in this paper consists of
stationary symmetric $\alpha$-stable ($\SAS$) processes, $\alpha \in
(0,2)$. Recall that a random variable $X$ is $\SAS$ if its
characteristics function has the form
$
\Eb[\exp(i\xi X)] = \exp(-\sigma^\alpha |\xi|^\alpha),
$
$\xi\in \R$, for some $\sigma\geq 0$, and a stochastic process is
$\SAS$ if all finite linear combinations of its marginals are $\SAS$
random variables. We refer the reader to
\cite{samorodnitsky:taqqu:1994} for information on these
processes. Note that non-degenerate $\SAS$ random variables have
infinite variance. 
A remarkable connection between stationary
$\SaS$ processes and ergodic theory was pointed out by
\cite{rosinski:1995}. Specifically, certain non-singular dynamical
systems appear in the integral representations of such processes, and
important  ergodic-theoretic properties of the dynamical systems
(often referred to as a flow) turn
out to be canonical in the sense that they do not change from one
representation of the process to another one. These ergodic-theoretic
properties have been shown to be useful in describing the boundary
between short memory and long memory in a stationary $\SaS$ process
for two important functionals: the partial sums and the partial
maxima of a process. The situation is the clearest for the partial
maxima. It was shown
in \cite{samorodnitsky:2004a} that the partial maxima of stationary
stable processes grow at the i.i.d. rate of $n^{1/\alpha}$ 
 if  and only if the underlying flow has a non-trivial dissipative component. 
The absence or presence of a non-trivial dissipative component in the flow
is also important for the partial sums of a process, even though in
this case other ingredients in the law of the process play a role; see
Section 9.6 in  \cite{samorodnitsky:2016}.

If the boundary between short memory and long memory is tied to a
particular functional of the process, and these boundaries are
related, but not identical, for the partial sums and the partial
maxima, it is of interest to understand where the boundary is for
other functionals.  A natural family of functionals to consider is
that of the $\ell^p$ functionals, $0< p<\infty$. These
functionals can be viewed as interpolating between the partial sums at
$p=1$ and the partial maxima at $p=\infty$.

In this paper, we study stationary stable processes associated with
dissipative flows and show that, under certain additional conditions, these
processes exhibit short-range dependence with respect to the $\ell^p$
functionals. The additional conditions depend on $p\in
(0,\infty)$. Our main results are in the form of  functional limit
theorems in the space $D([0,1])$ endowed  with the $M_1$
topology. For example, we show that 
under additional conditions, 
\begin{equation}\label{eq:proto-FLT}
    \left(
    n^{-1/\min(\alpha/p,2)} \left(
    \sum_{k=1}^{\lfloor nt \rfloor} \bigl( |X_k|^p  - m_{\alpha,p}\bigr) \right) : t\in [0,1]
    \right)
    \implies \bigl(Y(t): t\in[0,1]\bigr)
\end{equation}
$M_1$-weakly as $n\to\infty$,  for some centering constant $m_{\alpha,p}\geq 0$, where the limiting process $Y$ is a
L\'evy process.  The normalization $n^{-1/\min(\alpha/p,2)}$ and a L\'evy
process as the limit are all inherited from the
i.i.d. case. Since the standard delta method allows one one to
transform \eqref{eq:proto-FLT} into the corresponding functional limit
theorem for the $\ell^p$ functionals, which once again are of the same
form as in the i.i.d. case, we conclude that the stationary $\SaS$ processes we are considering are short
memory processes with respect to the $\ell^p$ functionals. In this
regard, the limit theorems we will prove help us to 
observe multiple phase transitions, with major role played  by the
relationship between $\alpha$ and $p$. When  $p> \alpha$, no extra
conditions are required for \eqref{eq:proto-FLT}, so 
all stationary $\SAS$ processes corresponding to a dissipative flow
have 
short memory with respect to the $\ell^p$ functional. This is,
however, no longer true when $p <\alpha$, when \eqref{eq:proto-FLT}
requires conditions in addition to having a dissipative flow.

A familiar class of processes to which our results apply is that of
doubly infinite MA (moving average) processes with $\SAS$ noise:
\begin{equation} \label{e:dblinf.MA}
X_n = \sum_{d\in \Z} c_{n+d} Z_{d}, \enspace n\in \Z,
\end{equation} 
where $\{Z_n:n\in\Z\}$ is an i.i.d. sequence of $\SAS$ random
variables and $c\in \ell^\alpha(\Z)$ (guaranteeing that the infinite
series converges). By Corollary \ref{cor:lp-limit-theory} below, \eqref{eq:proto-FLT} holds under the following conditions:
\begin{enumerate}
    \item 
    $\alpha<p$;
    \item 
    $\alpha \in (p,2p)$, $p>1$, $c$ has constant sign and satisfies the following power decay condition for 
    $q>\max(4+\alpha, 4\alpha)$:
    $$
    \limsup_{|d|\to\infty} |d|^q |c_d|^\alpha < \infty;
    $$
    \item 
    $\alpha>2p$ and $c$ satisfies the following integrability condition for some $\beta \in (0,1)$:
    $$
    \sum_{k\in \N} \left( 
    \sum_{d\in \Z}
    |c_d|^{\alpha/2} |c_{d-k}|^{\alpha/2} \right)^\beta < \infty.
    $$
\end{enumerate}

The three regimes above have rather different relationships with the
existing literature. This literature allows one to expect that, in the
case $\alpha<p$, 
little may be needed beyond regular variation and convergence of the
point processes of the type $\{\sum_{j=1}^n \delta_{(j/n,
  n^{-1/\alpha}X_j)}: n\in \N\}$, which we establish  in this
paper. Indeed, an application of point process convergence to
convergence of partial sums has to deal with the fact that  the
summation functional is only continuous when one both chooses an
appropriate topology and ``throws away'' the atoms of the point
process with relatively small values of the second coordinate. This
requires the discarded small values not contribute to the limit, and
in the case $\alpha<p$ the contribution of the small values often does
vanish in the limit. See e.g.  \cite{davis:hsing:1995} for
scalar limit theorems and  \cite{basrak:krizmanic:segers:2012} for 
functional limit theorems.  

By contrast, in the case of $\alpha \in (p,2p)$,  the literature is
sparse, and 
vanishing small values conditions are typically imposed separately to
obtain limit theorems for partial sums. For the partial sums of
moving average processes themselves, a functional limit theorem in the
$M_1$ topology has  been established under reasonably mild conditions
in \cite{tyran-kaminska:2010}. These results do not apply to the
$\ell^p$ functionals of moving average processes. To the best of our
knowledge, the 
only previously known explicit condition on the coefficient sequence
$c$ that would imply \eqref{eq:proto-FLT} is that only finitely many
of the coefficients are different from zero. 

Finally, the case of $\alpha>2p$ has been considered 
before as a part of the literature on high-moment functionals of
infinite-variance moving average processes, beginning with
\cite{hsing:1999} (who considered bounded functionals). The $\ell^p$
functionals with $\alpha>2p$ were later considered in
\cite{pipiras:taqqu:abry:2007} and
\cite{basse-oconnor:lachieze-rey:podgorski:2017}. Our results obtained
in this regime refine the covariance estimates developed in
\cite{pipiras:taqqu:abry:2007}, improve the limit theorems obtained
therein, and lift them to the functional setting.  We conjecture our
conditions in this case to be (nearly) sharp in the sense of
identifying a boundary between short-range and long-range dependence
with respect to $\ell^p$ functionals with $\alpha>2p$.

\begin{remark}
  {\rm 
A careful reader will have undoubtedly realized that most of the above
discussion concerning the process \eqref{e:dblinf.MA}  should probably
have little to do with the fact that the innovations $Z_d$, $d\in \Z$, have the
$\SaS$ distribution, but rather depends on the tail of these
innovations. We do not pursue this point in this paper. 
}
\end{remark}

If the flow underlying a stationary  $\SaS$ process has a
trivial dissipative component, then the flow is conservative, and
in this case the process has long-range dependence with respect to the
partial maxima regardless of anything else
(\cite{samorodnitsky:2004a}). It  would be interesting to see if the
same is true with respect to the $\ell^p$ functionals when $p$ is
finite, but sufficiently large. We will address this question in the companion work
\cite{samorodnitsky:stojanovic:2026+}.

This paper is organized as follows. In Section \ref{sec:setup} we
provide the relevant background on representations of stationary
$\SAS$ processes and their connection to ergodic theory. In Section
\ref{sec:main-results} we state our main results in the three regimes
$\alpha<p$, $\alpha \in (p,2p)$ and $\alpha > 2p$, and we give a proof
in the $\alpha<p$ case (modulo the convergence of point processes) for
the related $p$-sum functionals in place of the $\ell^p$ functionals. The
remaining sections are devoted to proving the main
results. We prove the  point process convergence and establish a  
number of preliminary results in Section 
\ref{sec:preliminary}. In Section
\ref{sec:intermediate-p} we prove the main result for $p$-sums in the
$\alpha \in (p,2p)$ case. The crucial step here is an asymptotic
estimate relating the decay rate of the kernel in a spectral
representation of a dissipatively-driven $\SAS$ process to a vanishing
small values condition that we obtain in Subsection
\ref{sec:Estimates-Intermediate-p}. In Section \ref{sec:small-p} we
prove the main result, again for the $p$-sums, in the case
$\alpha>2p$. In  Subsection \ref{sec:proof-FLT-small-p}
we 
discuss related results that inform our conjecture of near optimality
of our conditions in the scalar setting. Finally, the results for the
$p$-sums are converted into the main results
for the $\ell^p$ functionals 
in Section \ref{sec:proof-lp-functionals}. 

We close this section with some notation and conventions used in the
paper.  
\begin{itemize}
    \item 
    If $S$ is a locally compact Polish space with a Radon measure $\mu$, we write $P\sim \PRM(\mu)$ to mean that $P$ is a Poisson random measure on $S$ with mean measure $\mu$.
    \item The Lebesgue measure on $\R$ is denoted by $\lambda$, and 
    for an interval $(a,b)$, $\lambda_{(a,b)}$ is the
     Lebesgue measure on $(a,b)$.
    \item $\nu_\alpha$ is a Radon measure on $\R$  with the density
$(\alpha/2)|x|^{-(\alpha+1)}$ with respect to the Lebesgue measure.
    \item We will always use $C_\alpha$ to denote the so-called 
    $\alpha$-stable constant; see \cite{samorodnitsky:taqqu:1994}. 
\end{itemize}

\section{Background}\label{sec:setup}

Any $\SAS$ process $\{X_n:n\in \Z\}$ admits an integral representation
in law of the form 
\begin{equation}\label{eq:proto-spectral-rep}
    \{X_n:n\in \Z\} \eqd 
    \left\{
    \int_E f_n dM : n\in \Z
    \right\},
\end{equation}
where $M$ is an independently scattered  $\SAS$ random measure on a 
measurable space $(E,\Ec)$ with a $\sigma$-finite control measure $m$,
and  $f_n$, $n\in\Z$, are deterministic $\lp^\alpha(m)$
functions. The reader may consult \cite{samorodnitsky:taqqu:1994} for
more details.  If the $\SaS$ process is stationary, then the functions
$f_n$, $n\in \Z$, can be taken to be of the form 
$$
f_n
=
a_n \left( \frac{d m\circ \phi^{n}}{dm}\right)^{1/\alpha} f\circ \phi^n, 
$$
where $f\in \lp^\alpha(m)$ is a fixed function, $\phi: E\to E$ is a
non-singular transformation (i.e. it is a bi-measurable bijection such that $m\circ \phi^{-1} \sim m$), and $\{a_n:n\in \Z\}$ is a cocycle relative to the flow generated by $\phi$, given explicitly by
\begin{equation*}
    \begin{split}
        a_n 
        =
        \begin{cases}
            \prod_{k=0}^{n-1} u \circ \phi^k, &n>0\\
            1, &n=0 \\
            \prod_{k=1}^{-n} u\circ \phi^{-k}, &n<0
        \end{cases}
    \end{split}
\end{equation*}
for a fixed measurable map $u: E\to \{\pm1\}$. The group of
transformations $(\phi^n)$ is referred to as {\it a flow}. 
This representation is
due to \cite{rosinski:1995}. 

Let $E=C(\phi)\cup D(\phi)$ be the Hopf decomposition of $E$ into
$\phi$-invariant sets, such that $\phi$ acts conservatively on
$C(\phi)$ and dissipatively on $D(\phi)$; see \cite{aaronson:1997} for
the relevant notions. It was shown by \cite{rosinski:1995} that this
decomposition of $E$ induces a unique-in-law decomposition of a
stationary $\SaS$ process into a sum of two independent stationary $\SAS$ processes
$$
\{X_n:n\in\Z\} 
\eqd 
\left\{X^{(D)}_n := \int_{D(\phi)} f_n dM:n\in \Z \right\}
+ 
\left\{X^{(C)}_n:= \int_{C(\phi)} f_n dM :n\in \Z \right\},
$$
with $(f_n)$ of the form above, and $\{X^{(C)}_n:n\in \Z\}$ is
associated with a conservative flow, while $\{X^{(D)}_n:n\in \Z\}$  is
associated with a dissipative flow. 

In this paper we consider stationary $\SAS$ processes that are
dissipatively-driven. That is, their conservatively-driven component
described above vanishes and so $\{X_n:n\in \Z\}$ coincides with $
\{X_n^{(D)}:n\in \Z\}$. It was shown by \cite{rosinski:1995} that all such
processes admit a mixed moving average representation, which is an
integral 
representation of the form 
\begin{equation}\label{eq:LC-integral-rep}
    \{X_n: n\in \Z\} \eqd \left\{ \int_{W\times\R} f(w,u-n)\, d{M(w,u)} : n\in \Z \right\}.
  \end{equation}
In this representation the underlying measure space is
$$
(E= W\times \R,\,  \Ec = \Wc \otimes \Bc(\R), \, m = \nu \otimes \lambda),
$$
where $(W,\Wc)$ is a standard Borel space endowed with a finite
measure $\nu$. The flow 
is given by $\phi(w,u) = (w,u-1), \enspace w\in W, u\in \R$; it
preserves the measure $m$. 
The function $f \in \lp^\alpha(m)$ is  the \emph{kernel} of the
integral representation. By the   Kuratowski theorem 
(see  \cite{aaronson:1997}) we may and will assume that $W$ (and,
hence, $E$) is  a locally compact Polish space.

\begin{remark}
The representation \eqref{eq:LC-integral-rep} of a process as an
integral withn respect to a  $\SAS$ random measure can alternatively
written as a representation as an integral with respect to a Poisson
random measure.
Let $P$ be a Poisson random measure on $(\R\times W\times \R)$ with
mean measure $\nu_\alpha \otimes \nu \otimes \lambda$. 
Then the following representation in law holds:  
\begin{equation}\label{eq:Pois-representation}
    \{X_n : n\in \Z\} \eqd \left\{ C_\alpha^{1/\alpha}\int_{\R\times
        W\times \R} x f(w, u-n) \, dP(x,w, u) : n\in \Z \right\},
\end{equation}
where $C_\alpha>0$ is the so-called $\alpha$-stable constant; see
\cite{samorodnitsky:taqqu:1994}. 
\end{remark}

\section{Main Results}\label{sec:main-results}

We will present our results in two closely related flavours. We first
present the limit theory we develop for the \emph{$p$-sums} of
dissipatively-driven stationary $\SAS$ processes, of the 
form
\begin{equation}\label{eq:pth-power-process}
    \xi_{n}(t) = b_{n, \alpha, p} \sum_{j=1}^{\lfloor nt \rfloor} 
    ( |X_j|^p - \Ind_{\{ \alpha> p\}} \Eb[ |X_j|^p] ), \enspace t\geq
    0.
  \end{equation}
The  $\ell^p$ 
functionals of dissipatively-driven stationary $\SAS$ processes have
the form 
\begin{equation}\label{eq:lp-functional-process}
    \Xi_n(t) = a_{n,\alpha,p}
    \left(  \bigg(\sum_{j=1}^{\lfloor nt\rfloor} |X_j|^p \bigg)^{1/p} - \Ind_{\{ \alpha>p\}} (nt \Eb[|X_1|^p])^{1/p}
    \right),
    \enspace t\in [0,1], 
\end{equation}
and their limit theory is 
closely related to   the limit theory of the $p$-sums. In both cases
$\{X_n:n\in \Z\}$ is a stationary $\SAS$ process with integral 
representation \eqref{eq:LC-integral-rep}. The normalizing constants
in \eqref{eq:pth-power-process} and \eqref{eq:lp-functional-process}
are, correspondingly, 
\begin{equation}\label{eq:b_n-normalizing-seq}
    \begin{split}
        b_{n,\alpha,p} =
        \begin{cases}
            n^{-p/\alpha}, &\alpha< 2p,\\
            n^{-1/2}, &\alpha> 2p 
        \end{cases}
    \end{split}
\end{equation}
and 
\begin{equation}
    \begin{split}
        a_{n,\alpha,p} 
        =
        \begin{cases}
            n^{-1/\alpha}, &\alpha<p,\\
            n^{1-p/\alpha-1/p}, &\alpha\in (p,2p),\\
            n^{1/2-1/p}, &\alpha>2p; 
        \end{cases}
    \end{split}
\end{equation}
we do not consider the boundary cases $\alpha=p$ and $\alpha=2p$ in
this paper.

Note that $\Pb(|X_1|^p>x)\sim Cx^{-\alpha/p}$ as $x\to\infty$, so
$|X_1|^{p}$ has finite mean only when $\alpha>p$, and finite variance
only when $\alpha>2p$. This leads to  three regimes: the ``large $p$''
regime $p>\alpha$, the ``intermediate $p$'' regime $p\in
(\alpha/2,\alpha)$, and the ``small $p$'' regime  $p<\alpha/2$.  As in
the i.i.d. case, centering by the mean is necessary if the mean is
finite, and a Gaussian limit is obtained if the variance is finite. We
draw the attention of the reader to the fact that L\'evy processes (or
a simple transformation of such processes) appear as limits in all cases, which we
view as an indication of short memory.

The first theorem describes the behaviour of the $p$-sums in the small
and intermediate $p$ regimes. Here and below, we use the  notation $S_{\alpha}(\sigma,\beta,\mu)$ to denote an $\alpha$-stable law with scale $\sigma>0$, skewness 
    $\beta \in [-1,1]$, and shift $\mu \in \R$; see
    \cite{samorodnitsky:taqqu:1994}.

    We also denote  $D= W\times (0,1)$ in the notation of
    \eqref{eq:LC-integral-rep}. 
    
\begin{theorem}\label{thm:FCLT-Heavy-Tailed}
    Let $\{X_n : n \in \N\}$ be a stationary $\SAS$ process driven by
    a dissipative flow with integral representation \eqref{eq:LC-integral-rep} and let $Y_{\alpha/p} = (Y_{\alpha/p}(t): t\in [0,1])$ be a $\alpha/p$-stable L\'evy process with 
    $$
    Y_{\alpha/p}(1) \sim S_{\alpha/p}(\sigma_{\alpha,p},1,0),  
    $$
    where 
    \begin{equation} \label{e:sigma.ap}
    \sigma_{\alpha,p} = 
    \begin{cases}
        \Big(\cos\left(\frac{\pi\alpha}{2p}\right) \Gamma(1-\alpha/p)\Big)^{p/\alpha}, &\alpha<p,
        \\
        \bigg(|\cos(\frac{\pi\alpha}{2p})| \frac{\Gamma(3-\alpha/p)}{\alpha/p-1}\bigg)^{p/\alpha}, &\alpha\in(p,2p).
    \end{cases}
    \end{equation}
    The functional limit theorem
    \begin{equation}\label{eq:FCLT-HT}
            (\xi_{n}(t) : t\in[0,1]) \implies C_{\alpha,p,f} \bigl(Y_{\alpha/p}(t) : t\in[0,1]\bigr) 
    \end{equation}
  as $n\to \infty$,  weakly in $D([0,1])$ equipped with the $M_1$ topology, 
holds under the either of the following sets of conditions.
    \begin{enumerate}
        \item 
        $\alpha \in (0,p)$.
        \item 
        $\alpha \in (p,2p)$, $p>1$, $f$ has constant sign, and there
        is $q>\max(4+\alpha, 4\alpha)$ such that 
        \begin{align}\label{eq:FCLT-HT-kernel-decay}
            &\int_{\phi^{d}(D)} |f|^\alpha dm  \leq C |d|^{-q},
              \enspace d\in \Z.  
        \end{align}
    \end{enumerate}
    Under the above conditions, the constant appearing in \eqref{eq:FCLT-HT} is finite and given by
    \begin{equation}\label{eq:FCLT-limiting-constant-1}
       C_{\alpha, p,f } = 
       C_\alpha \int_{W\times (0,1)}
    \bigg( \sum_{j\in \Z} |f(v,u-j)|^p \bigg)^{\alpha/p} m(dv\times du).
    \end{equation}
\end{theorem}

Notice that the relationship between 
$\alpha$ and $p$ on its own does not determine the type of the limit
theorem the $p$-sums satisfy; the decay rate of the kernel $f$ also
plays a critical role.  This can be seen, for instance, from the fact
that, when $\alpha\in (p,2p)$, the limiting constant in
\eqref{eq:FCLT-limiting-constant-1}  blows  up if $f$ decays
sufficiently slowly (in that case  the condition
\eqref{eq:FCLT-HT-kernel-decay} simply fails). 
This phenomenon is not present when $\alpha<p$. As we explained above,
this means that, when $p<\alpha$, the decay rate of $f$  becomes a
part of the boundary between short-range
and long-range dependence.

\begin{remark}
  {\rm 
    The preceding theorem uses the $M_1$ topology on $D([0,1])$
    instead of the more typical $J_1$ topology. Indeed, unless the
    kernel $f$ is supported on a single translate of the set $D$,
    multiple large
    terms in the sum \eqref{eq:pth-power-process} will accumulate and,
    in the limit, coalesce. The $J_1$ metric views functions with such 
    nearby but distinct jumps as being far apart, 
    hence it cannot handle such a situation. 
    Notice that, when the kernel $f$ is
    supported on a single translate of the set $D$, the process
    $\{X_n:n\in \Z\}$ is an i.i.d. sequence, so the limit theorems do
    work under the $J_1$ topology. This is a known phenomenon; see e.g.
    Theorem 1 in
    \cite{avram:taqqu:1992}. We refer the reader to
    \cite{billingsley:1999} and \cite{whitt:2002} for more
    information  on the $J_1$ and $M_1$
    topologies.

    We also mention that the assumption that $f$ is of constant sign
    in the case $\alpha\in (p,2p)$  is used only to prove tightness in
    the $M_1$ topology, and not for convergence of the
    finite-dimensional distributions. 
    }
\end{remark}

The ``large $p$'' case of the theorem essentially follows from the
point process convergence established below in Proposition
\ref{prop:PP-convergence}, as we show now. 

\begin{proof}[Proof of Theorem \ref{thm:FCLT-Heavy-Tailed} in 
  the case $\alpha \in (0,p)$]
 We use the point process convergence established below in Proposition
 \ref{prop:PP-convergence} with $k=1$ and $R_1=\infty$. Applying the
 mapping $x\mapsto |x|^p$ on the second coordinate and appealing to
 Theorem 8.3.1 in \cite{kulik:soulier:2020} establishes the 
  weak limit \eqref{eq:FCLT-HT} in the sense of convergence in
  finite-dimensional distributions. It therefore remains only to show
  that $\{\xi_n:n\in \N\}$ is $M_1$-tight. However, this is immediate
  by Theorem 12.12.3 in \cite{whitt:2002} as the paths of $\{\xi_n\}$ are
  non-decreasing, so they have zero $M_1$ oscillation. 
\end{proof}

\begin{theorem}\label{thm:FCLT-Light-Tailed}
    Let $\{X_n : n\in \N\}$ be a stationary $\SAS$ process as in
    Theorem \ref{thm:FCLT-Heavy-Tailed} and let $B = (B(t): t\in
    [0,1])$ be a standard Brownian motion. If $\alpha> 2p$ and $f$
    satisfies the following  condition 
    \begin{align}\label{eq:finite-covariation} 
            \sum_{k\in \N} \left( \int_{D} |f|^{\alpha/2} |f\circ \phi^k|^{\alpha/2} dm \right)^\beta &< \infty \text{ for some } \beta\in (0,1), 
    \end{align}
    then the following functional limit theorem holds:
    \begin{equation}\label{eq:FCLT-LT}
        (\xi_{n}(t) : t\in [0,1]) \implies \sigma (B(t) : t\in[0,1]) 
    \end{equation}
    as $n\to \infty$, weakly in $D([0,1])$ equipped with the $J_1$
    topology. Here,
    $
    \sigma^2 = \Var(|X_0|^p) + 2\sum_{k\in \N}
    \Cov(|X_0|^p, |X_k|^p)\in (0,\infty).
    $
\end{theorem}

\begin{remark}\label{rem:fdd-finite-covariation}
  {\rm
We will see that the limit theorem \eqref{eq:FCLT-LT} holds in the
sense of convergence in finite dimensional distributions under a
weaker version of \eqref{eq:finite-covariation} with $\beta=1$. 
By the Cauchy-Schwarz inequality a sufficient condition for (the
stronger version of) 
\eqref{eq:finite-covariation} is that \eqref{eq:FCLT-HT-kernel-decay}
holds with some $q>2$.
}
\end{remark}

The rate of decay of the shifted integrals in the left-hand side of
\eqref{eq:FCLT-HT-kernel-decay} carries information on the limiting
behaviour of $\ell^p$ functionals of dissipatively driven stable
processes, and it can be used to  identify a phase transition in that
behaviour. We believe that for $p<\alpha/2$, the value $q=2$ in
\eqref{eq:FCLT-HT-kernel-decay} is critical and points to the boundary
between short-range and long-range dependence 
with respect to these functionals; see the discussion in Remark
\ref{rem:small-p-decay-optimality} below. 

The following corollary translates the above theorems for the \emph{$p$-sums} of
dissipatively-driven stationary $\SAS$ processes to the $\ell^p$
functionals of these processes, defined in \eqref{eq:lp-functional-process}. 

\begin{corollary}\label{cor:lp-limit-theory}
   In the notation of Theorems \ref{thm:FCLT-Heavy-Tailed} and
   \ref{thm:FCLT-Light-Tailed}, the following limit theorems hold. 
    \begin{enumerate}
        \item 
        If $\alpha\in (0,p)$, then
        \begin{equation}\label{eq:lp-limit-large-p}
            (\Xi_n(t) : t\in [0,1]) \implies ( C_{\alpha,p,f}^{1/p} Y_{\alpha/p}^{1/p}(t) : t\in [0,1])
        \end{equation}
       as $n\to\infty$, weakly in $D([0,1])$ equipped with the $M_1$
       topology. 
        \item 
        If $\alpha \in (p,2p)$, then under condition (2) of Theorem \ref{thm:FCLT-Heavy-Tailed},
        \begin{equation}\label{eq:lp-limit-intermediate-p}
            (\Xi_n(t) : t\in [0,1]) \implies 
            \left( p^{-1} \bigl(t \Eb[|X_0|^p]\bigr)^{1/p-1} C_{\alpha,p,f} Y_{\alpha/p}(t) : t\in[0,1]
            \right)
        \end{equation}
         as $n\to\infty$, weakly in $D([0,1])$ equipped with the $M_1$
       topology. 
        \item 
        If $\alpha> 2p$, then under condition \eqref{eq:finite-covariation},
        \begin{equation}\label{eq:lp-limit-small-p}
            (\Xi_n(t): t\in[0,1]) \implies 
            \left( 
            p^{-1}\bigl(t\Eb[|X_0|^p]\bigr)^{1/p-1} \sigma B(t): t\in[0,1]
            \right)
        \end{equation}
        as $n\to\infty$, weakly in $D([0,1])$ equipped with the $J_1$
       topology. 
    \end{enumerate}
\end{corollary}

\section{Preliminary Results}\label{sec:preliminary}

\subsection{Some Properties of the Integrals with Respect to $\SAS$ Random Measures}

In this section, we will catalog certain properties of
dissipatively-driven stationary $\SAS$ processes obtained by 
modifying the kernel appearing in the spectral representation
\eqref{eq:LC-integral-rep}. Define following truncations of the kernel $f$:
$$
f^{(R)} = \sum_{d= -R}^{R} f \Ind_{\phi^d(D)}, \enspace R\in \N_0\cup \{\infty\}.
$$
As the truncated kernels are all in $\lp^\alpha(m)$, we can define 
\begin{equation}\label{eq:truncated-variables}
    X_n^{(R)} = \int_E f^{(R)} \circ \phi^n dM, \enspace n\in \Z, \, R\in \N_0\cup\{\infty\},
\end{equation}
which forms the spectral representation of a  dissipatively-driven
stationary $\SAS$ process $\{X^{(R)}_n: n\in \Z\}$. Let  
\begin{equation}\label{eq:uniform-correlation-coefficient}
    \rho^{(R)}_k = 
    \sup\left\{ \frac{|\Cov(X,Y)|}{\Var(X)^{1/2}\Var(Y)^{1/2}}: X\in \lp^2\bigl(\Gc^{(R)}_{1,i}\bigr), \, Y\in \lp^2\bigl(\Gc^{(R)}_{i+k,\infty}\bigr), \, i\in \N
    \right\}, \enspace k \in \N_0,
\end{equation}
with $\Gc^{(R)}_{s,t} = \sigma\bigl(\bigl\{ X^{(R)}_j : s\leq j \leq
t\bigr\}\bigr)$ for $-\infty \leq s\leq t \leq \infty$. The following
lemma is trivial but important. 

\begin{lemma}\label{lem:m-dependent-stationary}
    For all $R\in \N_0$, the process $\{X^{(R)}_n: n\in \Z\}$ is
    stationary and $(2R+1)$-dependent, and   $
    0 \leq \rho^{(R)}_k \leq \Ind_{[0,2R]}(k)$, $k\in \N_0$.
  \end{lemma}

Consider again the stationary $\SAS$ process $\{X_n:n\in\Z\}$ with
spectral representation \eqref{eq:LC-integral-rep}. We observe that
when the kernel $f$ takes only one sign, then the process is
associated, meaning that for any $n\in \N$ and any coordinate-wise
bounded, non-decreasing, measurable functions $f,g:\R^n \to \R$, we
have 
$$
\Cov( f(X_0, \dots, X_{n-1}), g(X_0, \dots, X_{n-1})) \geq 0;
$$
see \cite{lee:rachev:samorodnitsky:1990}. Since applying pointwise a
monotone
transformation to an associated process preserves association, we
immediately obtain the following statement, which will be used n
Section \ref{sec:proof-FLT-intermediate-p}.

\begin{lemma}\label{lem:association}
    Let $\{X_n: n\in \Z\}$ be a stationary $\SAS$ process with
    spectral representation \eqref{eq:LC-integral-rep}. If the kernel
    $f$ has constant sign, then for any monotone function $\varphi: \R \to \R$, the process $\{ \varphi(X_n) : n\in \Z\}$ is associated.
  \end{lemma}

\subsection{Point Process Convergence}
For $k\geq 1$ and $R_1,\dots,R_k\in \N_0 \cup \{\infty\}$,
$$
N_n^{(R_1,\dots,R_k)}
=
\sum_{j=1}^n \delta_{(j/n, \, n^{-1/\alpha} X_j^{(R_1)}, \dots,
  n^{-1/\alpha} X_j^{(R_k)} )}, \enspace n\in \N,
$$
is a sequence of point processes in $[0,1]\times \bbr^k$ based on the
$\SaS$ random variables defined in
\eqref{eq:truncated-variables}. On an event of probability 1, without
changing the definition, we can 
change the domain of these point processes from $[0,1]\times
\bbr^k$ to $[0,1]\times X^{(k)}$, where $X^{(k)}=[-\infty,\infty]^k\setminus
\{0\}$ (recall that the relatively compact sets in $X^{(k)}$ are the 
  bounded away from the origin sets). We state now a result 
 showing that this sequence of point processes
converges weakly to a cluster Poisson random measure on $[0,1]\times
X^{(k)}$,  generalizing 
Theorem 3.1 in \cite{resnick:samorodnitsky:2004}. 
We  denote by $\Mcc_p(S)$ the space of Radon point measures on a
locally compact Polish space $S$. This space is 
endowed with the vague topology and the corresponding Borel
$\sigma$-field, which agrees with the $\sigma$-field generated by the
projections; see \cite{resnick:1987}. The proposition below can be
proven using the argument nearly identical to that in Theorem 3.1 of
\cite{resnick:1987}; we avoid repeating it. 

\begin{prop}\label{prop:PP-convergence}
    For any $k\geq 1$ and $R_1, \dots, R_k \in \N_0\cup \{\infty\}$ 
   \begin{equation}\label{eq:PP-convergence}
        N_n^{(R_1,\dots, R_k)} \implies N^{(R_1, \dots, R_k)}_*
    \end{equation}
 as $n\to \infty$, weakly    in $\Mcc_p([0,1] \times X^{(k)})$.  Here,
    $$
    N^{(R_1, \dots, R_k)}_* = \sum_{l\in \N} \sum_{j\in \Z} 
    \delta_{(T_l, C_\alpha^{1/\alpha}J_l f^{(R_1)}(V_l, U_l-j), \dots, C_\alpha^{1/\alpha}J_l f^{(R_k)}(V_l, U_l-j) ) },
    $$
    and $\{(T_l, J_l, V_l, U_l) : l\in \N\}$ is a measurable
    enumeration of the points of $\PRM(\lambda_{(0,1)} \otimes
    \nu_\alpha \otimes \nu \otimes \lambda_{(0,1)})$ on $[0,1]\times
    \R\times W\times [0,1]$.  In particular $N^{(R_1, \dots,
      R_k)}_*\in \Mcc_p([0,1] \times X^{(k)})$ a.s..
\end{prop}

\section{Proof of Theorem \ref{thm:FCLT-Heavy-Tailed} 
in the case $\alpha\in(p,2p)$} \label{sec:intermediate-p}

\subsection{Preliminary Estimates}\label{sec:Estimates-Intermediate-p}
We start by outlining our strategy  of proving \eqref{eq:FCLT-HT} in the sense of
convergence of finite-dimensional distributions. This part of the
argument will culminate in  Proposition \ref{prop:FCLT-fdd-Heavy-Tailed}.

For the convergence of finite-dimensional distributions it is enough
to show 
that for any $k\geq 1$ and integer times $0=t_0<t_1<\dots< t_k$, 
\begin{equation}\label{eq:FCLT-HT-fdd-diff}
    \left( 
    \xi_n(t_i) - \xi_{n}(t_{i-1}) =
    \sum_{j=nt_{i-1}+1}^{n t_i} 
    \frac{|X_j|^p - \Eb[ |X_j|^p]}{n^{p/\alpha}}: i=1,\dots,k
    \right)
    \implies
    ( C_{\alpha,p,f} Y_{i}: i=1, \dots,k )
\end{equation}
as $n\to \infty$. Here, $Y_1, \dots, Y_k$ are independent $\alpha/p$-stable
random variables, 
$$
Y_{i} \sim S_{\alpha/p}( \sigma_{\alpha,p}(t_i -
t_{i-1})^{p/\alpha},1,0), \ i=1, \dots, k, 
$$
and  $\sigma_{\alpha, p}$ is as  in Theorem
\ref{thm:FCLT-Heavy-Tailed}; see Exercise 9.10.7 in
\cite{samorodnitsky:2016}. We replace each random variable $X_j$ in
\eqref{eq:FCLT-HT-fdd-diff} with its ``truncation'' $X_j^{(R)}$ as in
\eqref{eq:truncated-variables} and show that 
\begin{equation}\label{eq:FCLT-HT-fdd-diff-truncated}
    \left( 
    \xi_n^{(R)}(t_i) - \xi_{n}^{(R)}(t_{i-1})
    : i=1,\dots,k
    \right)
    \implies
    (C^{(R)}_{\alpha,p,f} Y_{i}: i=1, \dots,k )
\end{equation}
as $n\to \infty$, where 
\begin{equation}\label{eq:pth-power-process-truncated}
    \xi_n^{(R)}(t) = 
    n^{-p/\alpha} \sum_{j=1}^{\lfloor nt \rfloor} 
    (|X_j^{(R)}|^p - \Eb[ |X_j^{(R)}|^p ]), \enspace t\in [0,1]
\end{equation}
for  $n\geq 1$ and 
$$
C^{(R)}_{\alpha,p,f} = C_\alpha \int_{W\times (0,1)} 
    \bigg( \sum_{j\in \Z} |f^{(R)}(v,u-j)|^p \bigg)^{\alpha/p} m(dv\times du).
$$
Since the   right-hand side of
\eqref{eq:FCLT-HT-fdd-diff-truncated} converges a.s. to  the
right-hand side of \eqref{eq:FCLT-HT-fdd-diff} as $R\to\infty$,  to
derive \eqref{eq:FCLT-HT-fdd-diff} from
\eqref{eq:FCLT-HT-fdd-diff-truncated} we need to show that the
left-hand side of the latter approximates well enough the left-hand
side of the former. This will be done in the remainder of this
subsection, culminating in Corollary
\ref{cor:Slutsky-Estimate-Remove-Truncation}. We start by separating
the ``large jumps'' from the ``small jumps''.  For $k\geq 1$, times
$t_0, \dots,t_k$ as above and $\theta\geq 0$ we define
\begin{equation}\label{eq:large-zeta-truncated}
    \zeta^{(R)}_{n,\theta,i}
    = 
    \sum_{j=nt_{t-i} + 1}^{n t_i} 
    \bigl(\big|X_j^{(R)}\big|/n^{1/\alpha}
    \bigr)^p
    \Ind_{\{ |n^{-1/\alpha} X^{(R)}_j| > \theta\}}
\end{equation}
and
\begin{equation}\label{eq:small-omega-truncated}
    \omega^{(R)}_{n,\theta,i}
    =
    \sum_{j=nt_{t-i} + 1}^{n t_i} 
    \bigl(\big|X_j^{(R)}\bigr|/n^{1/\alpha}
    \big)^p
    \Ind_{\{ |n^{-1/\alpha} X^{(R)}_j| \leq \theta\}}, 
\end{equation}
$i=1,\dots,k$, $n\geq 1$. In this notation we will omit $R$  when
$R=\infty$ and $\theta$ when $\theta=0$. In order to estimate the sum
of the absolute deviations, 
$$
\sum_{i=1}^k \big|\xi_n(t_i) - \xi_n(t_{i-1}) - \big(\xi^{(R)}_n(t_i) - \xi_n^{(R)}(t_{i-1}) \big)\big| 
= \sum_{i=1}^k \big|\zeta^{(R)}_{n,i} - \zeta_{n,i} -
\Eb[\zeta^{(R)}_{n,i} - \zeta_{n,i}]\big|, 
$$
we  separate the deviations due to the ``large jumps'' 
\begin{equation}\label{eq:LJSJ-Decomposition-large-jumps}
    \sum_{i=1}^k \big|\zeta^{(R)}_{n,\theta,i} - \zeta_{n,\theta,i}\big|,
\end{equation}
from those due to the ``small jumps'' and the drift
\begin{equation}\label{eq:LJSJ-Decomposition-small-jumps}
    \sum_{i=1}^k \big|\omega^{(R)}_{n,\theta,i} - \omega_{n,\theta,i}
    - \Eb[\zeta^{(R)}_{n,i} - \zeta_{n,i}]\big|. 
\end{equation}

The reason for such a decomposition is that one estimates the
expressions \eqref{eq:LJSJ-Decomposition-large-jumps} and
\eqref{eq:LJSJ-Decomposition-small-jumps}  using very different
tools. The point process convergence of Proposition
\ref{prop:PP-convergence} allows us to control the 
 deviations due to the ``large jumps'' but not those due to the
 ``small jumps''. Controlling the latter requires the additional
 assumption \eqref{eq:FCLT-HT-kernel-decay} on   the speed of
 decay of the kernel $f$ under shifts.  This is similar to the common
 ``vanishing small values'' condition which is widely
used in the extreme value theory literature, see e.g. 
\cite{bartkiewicz:jakubowski:mikosch:winterberger:2011}, 
\cite{davis:hsing:1995}, 
\cite{buritica:mikosch:winterberger:2023}. See Remark
\ref{rem:vanishing-small-values} for additional discussion.

We start by bounding the deviations in the ``large jumps'' in
\eqref{eq:LJSJ-Decomposition-large-jumps}.  

\begin{lemma}\label{lem:large-jump-estimate}
    For all $\theta,\epsilon>0$ and $i=1,\ldots, k$, 
     $$
    \lim_{R\to\infty} \limsup_{n\to \infty} 
    \Pb\bigg( 
    |\zeta^{(R)}_{n,\theta,i} - \zeta_{n,\theta,i}| 
    > \epsilon
    \bigg)
    =0. 
    $$
\end{lemma}

\begin{proof}
 By stationarity it is enough to consider the case $i=1$, and for
 typographical convenience  we take $t_1=1$, so we need to show that 
      \begin{equation}
        \begin{split}\label{eq:large-jump-control}
            \lim_{R\to \infty} \limsup_{n\to \infty} 
            \Pb\Bigg( 
                        \sum_{j=1}^n
            \bigl(\big| X^{(R)}_j\big|/n^{1/\alpha}\big)^p
            \Ind_{ \left\{ |X^{(R)}_j|/n^{1/\alpha} > \theta
            \right\} }
            -
            \bigl(\big| X_j\big|/n^{1/\alpha}\big)^p
            \Ind_{ \left\{ |X_j|/n^{1/\alpha} > \theta \right\}}
            \bigg|
            > \epsilon \Bigg) 
            = 0.
        \end{split}
    \end{equation}
     To this end, define 
    $$
    N^{(R,\infty)}_n = \sum_{j=1}^n 
    \delta_{(j/n, \, n^{-1/\alpha} X_j^{(R)}, \, n^{-1/\alpha} X_j)}
    $$
    and, in the notation of Proposition \ref{prop:PP-convergence}, 
    \begin{equation}\label{eq:LJC-limiting-PP}
        N_*^{(R,\infty)} = \sum_{l\in \N} \sum_{j\in \Z} 
        \delta_{(T_l, C_\alpha^{1/\alpha}J_l f^{(R)}(V_l, U_l-j),
          C_\alpha^{1/\alpha}J_l f(V_l, U_l-j) ) }. 
      \end{equation}
    By the above proposition, 
        $
    N_n^{(R,\infty)} \implies N_*^{(R,\infty)}
    $
    as $n\to \infty$, weakly  in $\Mcc_{p}([0,1] \times X^{(2)})$.    Let 
    \begin{equation}\label{eq:Dtheta-def}
        D_\theta(\mu) = 
        \int ( |x|^p \Ind_{\{|x| \in (\theta, \infty)\}}
        - |y|^p \Ind_{\{|y| \in (\theta, \infty)\}}) \mu( dt\times dx\times dy).
    \end{equation}
It is clear that $D_\theta: \Mcc_p([0,1] \times X^{(2)}) \to \R$ is a
well-defined map. In Lemma \ref{lem:Dtheta-continuity} below we will
show that  
    \begin{equation}\label{eq:Dtheta-continuity}
        \Pb( N_*^{(R,\infty)} \in \disc(D_\theta)) = 0,
    \end{equation}
    where $\disc(D_\theta)$ is the set of discontinuity points of $D_\theta$.
    By the continuous mapping theorem, for every $\epsilon>0$, 
    \begin{align*} 
        \limsup_{n\to\infty} \, 
        &\Pb\Bigg( 
            \bigg|
            \sum_{j=1}^{n} 
            \bigl(\big| X^{(R)}_j\big|/n^{1/\alpha}\big)^p
            \Ind_{ \left\{ |X^{(R)}_j|/n^{1/\alpha}> \theta
            \right\} }
            -
            \bigl(\big| X_j\big|/n^{1/\alpha}\big)^p
            \Ind_{ \left\{ |X_j|/n^{1/\alpha}> \theta \right\}}
            \bigg|
        \geq \epsilon 
          \Bigg)    \\
      \notag \leq 
    &\Pb \left( \big|D_\theta(N_*^{(R,\infty)})\big| \geq \epsilon \right). 
    \end{align*}
    Therefore, it is enough to show that 
    \begin{equation*}
        \lim_{R\to \infty} \Pb \left( |D_\theta(N_*^{(R,\infty)})| \geq \epsilon \right) = 0
    \end{equation*}
    for any $\epsilon>0$, and  by the Markov inequality, it is, in turn, enough
    to show that 
    \begin{equation}\label{eq:Dtheta-mean-limit}
        \lim_{R\to \infty} \E[|D_\theta(N^{(R,\infty)})|] = 0.
    \end{equation}
    By the triangle inequality and Campbell's formula for the Poisson random measure with the points $\{(T_l, J_l, V_l, U_l) : l\in \N\}$  and mean measure 
    $\Lambda := \lambda_{(0,1)} \otimes \nu_\alpha \otimes \nu \otimes \lambda_{(0,1)}$, the expectation above does not exceed 
    \begin{align}
            \sum_{j\in \Z} \int_{(0,1) \times \R \times W \times (0,1)}
        |H_\theta(C_\alpha^{1/\alpha} x f^{(R)}(v,u-j), C_\alpha^{1/\alpha} x f(v,u-j))| \Lambda(dt\times dx\times dv\times du), 
        \label{eq:LJC-Campbell}
    \end{align}
    where $H_\theta(x,y) = |x|^p \Ind_{\{|x| \in (\theta, \infty)\}}
        - |y|^p \Ind_{\{|y| \in (\theta, \infty)\}}$. For each $j\in \Z$ the  corresponding term in \eqref{eq:LJC-Campbell} can be rewritten as
    $$
    \int_{\phi^{j}(D)} \int_{\R\setminus \{0\}} |C_\alpha^{1/\alpha} x f(v,u)|^p 
    \Ind_{\{ 
    C_\alpha^{1/\alpha} |x| \in (|f(v,u)|^{-1} \theta, |f^{(R)}(v,u)|^{-1} \theta]\}}
    \nu_\alpha(dx) m(dv \times du).
    $$
    We now obtain through a straightforward computation that \eqref{eq:LJC-Campbell} equals to
    $$
    \frac{\alpha C_\alpha}{\alpha-p} \theta^{p-\alpha} 
    \int_{E} |f|^p\bigl( |f|^{\alpha-p} - |f^{(R)}|^{\alpha-p}\bigr) \, dm\to 0 \ \text{as} \ R\to\infty 
    $$
    by the dominated convergence theorem since $|f^{(R)}| \to |f| \in \lp^\alpha(m)$ pointwise.  This confirms \eqref{eq:Dtheta-mean-limit} and completes the proof.
\end{proof}

\begin{lemma}\label{lem:Dtheta-continuity}
    For all $\theta>0$ the map $D_\theta: \Mcc_p([0,1] \times
    X^{(2)}) \to \R$  in  \eqref{eq:Dtheta-def}  verifies \eqref{eq:Dtheta-continuity}.
\end{lemma}

\begin{proof}
     We will show that 
    $$
    \disc(D_\theta) \subseteq 
    \bigg\{ \mu\in \Mcc_p\bigl([0,1] \times X^{(2)}\bigr): 
    \mu(\{ (t,x,y) : x = \pm \theta, \pm \infty \text{ or } y= \pm \theta, \pm \infty \}) > 0 \bigg\} =: F_\theta
    $$
    and that $\Pb(N^{(R,\infty)}_* \in F_\theta) = 0$ for all $R\in \N$.
    
    Starting with the first claim, let $S_\theta:= \{(x,y) \in
    X^{(2)}: |x| \vee |y|>\theta\}$. 
Fix $\mu_\infty \in F_\theta^c$ and let $\{ \mu_n : n\in \N\}$ be a
sequence in $\Mcc_p([0,1] \times X^{(2)})$ converging vaguely to
$\mu_\infty$. By definition of $F_\theta^c$ the conditions of Lemma
7.1 in \cite{resnick:2007} are satisfied, and so there are 
 $N,P\in \N$ and, for all  $n\geq N$ and $n=\infty$, 
points $\big\{ (t_l^{(n)},x_l^{(n)}, y_l^{(n)}) :
 l=1,\dots, P\big\}\subseteq [0,1] \times S_\theta$ with finite
 components such that  
    $$
    \mu_n\bigl( ([0,1] \times S_\theta) \cap \cdot\bigr) =
    \sum_{l=1}^P \delta_{(t_l^{(n)}, x^{(n)}_l, y^{(n)}_l) }(\cdot) 
    $$
    and
  $$
        \big( (t_l^{(n)}, x^{(n)}_l, y^{(n)}_l) : l=1, \dots ,P \big) 
        \to 
        \big( (t_l^{(\infty)}, x^{(\infty)}_l, y^{(\infty)}_l) : l=1, \dots ,P \big)
  $$
    as $n\to \infty$ in $[0,1] \times X^{(2)}$ and, hence, also in
    $[0,1] \times \R^2$. By the continuity of $|\cdot|^p$, 
    $$
    D_\theta(\mu_n) = 
    \sum_{j=1}^P \left( |x_l^{(n)}|^p - |y_l^{(n)}|^p \right)
    \to 
    \sum_{j=1}^P \left( |x_l^{(\infty)}|^p - |y_l^{(\infty)}|^p \right)
    = D_\theta(\mu_\infty)
    $$
    as $n\to\infty$. This shows continuity of $D_\theta$ at all points
    in $F_\theta^c$, proving the first claim, and the second claim
    follows immediately from the continuity of the measure
    $\nu_\alpha$ governing the $(J_l)$ component of the underlying
    Poisson random measure. 
\end{proof}

We now turn our attention to bounding the deviations in the ``small
jumps'' in  \eqref{eq:LJSJ-Decomposition-small-jumps}, and we start by
considering the centering. 

\begin{lemma}\label{lem:SJ-difference-of-means}
    For all $\theta>0$ and $i=1,\ldots, k$, 
    $$
    \lim_{R\to\infty} \limsup_{n\to\infty}
       \big|\Eb\bigl[
   (\omega^{(R)}_{n,\theta,i} -
    \omega_{n,\theta,i}) -  (\zeta^{(R)}_{n,i} - \zeta_{n,i})     
    \bigr]\big| = 0. 
    $$
\end{lemma}

\begin{proof}
 Once again, we only look at the case $i=1$ and $t_1=1$, and then 
 the above expectation reduces to 
      \begin{equation*}
        n^{1-p/\alpha} 
        \Eb\bigg[
        |X^{(R)}_0|^p
        \Ind_{\left\{ 
        n^{-1/\alpha} |X^{(R)}_0|> \theta        \right\}}
        -        |X_0|^p
        \Ind_{\left\{         n^{-1/\alpha} |X_0|> \theta
        \right\}}        \bigg] \to \frac{\alpha C_\alpha}{\alpha-p}
      \theta^{p-\alpha} ( \|f^{(R)}\|_{\lp^\alpha(m)}^\alpha -
      \|f\|_{\lp^\alpha(m)}^\alpha ) 
    \end{equation*}
    as $n\to\infty$, where at the last step we used Lemma
    \ref{lem:Karamata-asymptotics}. 
      The last expression vanishes when $R\to \infty$, which completes
      the proof. 
\end{proof}

In light of the above lemma, it suffices to bound the deviations in
the centered ``small jumps'', 
$$
\sum_{i=1}^k \big| \omega^{(R)}_{n,\theta,i} - \omega_{n,\theta,i} - \Eb[
\omega^{(R)}_{n,\theta,i} - \omega_{n,\theta,i}]\big|. 
$$
This is the focus of the following theorem.

\begin{theorem}\label{thm:small-jump-estimate}
    Let $1 < p < \alpha < 2p$. Suppose that 
     there are positive summable sequences $\{\epsilon_j:  j\in \N\}$ and
     $\{\theta_d : d\in\bbz\}$   such that 
    \begin{align}
        \sum_{j=1}^\infty j\epsilon_j^{-2}\sum_{|d| =j+1}
        \theta_d^{-\alpha}\int_{\phi^{d}(D)} |f|^\alpha dm &< \infty
        \label{eq:kernel-decay-1} 
    \end{align}
    and 
  \begin{equation} \label{eq:kernel-decay-1a}
\sum_{j=1}^\infty j\epsilon_j^{-2}\sum_{|d| =j+1}
       \left(\int_{\phi^{d}(D)} |f|^\alpha dm\right)^{1/\alpha} <
       \infty. 
\end{equation}
    Then for any $\epsilon, \theta>0$ and $i=1,\ldots, k$, 
    \begin{equation}
        \begin{split}\label{eq:small-jump-control-fdd}
            \lim_{R\to \infty} \limsup_{n\to \infty} \, 
            \Pb\Big(
             \big| \omega^{(R)}_{n,\theta,i} - \omega_{n,\theta,i} - \Eb[ \omega^{(R)}_{n,\theta,i} - \omega_{n,\theta,i}]
            \big|
            > \epsilon
            \Big)       = 0.
        \end{split}
    \end{equation}
\end{theorem}

It is clear that the conditions of Theorem
\ref{thm:small-jump-estimate} require the ``shifted'' integrals $
\int_{\phi^d(D)} |f|^\alpha d m$ to decay fast enough as
$|d|\to\infty$. The assumption \eqref{eq:FCLT-HT-kernel-decay} in
Theorem \ref{thm:FCLT-Heavy-Tailed} turns out to be a sufficient condition.

\begin{corollary}\label{cor:small-jump-estimate-polynomial}
    Suppose that $1<p<\alpha< 2p$. If  \eqref{eq:FCLT-HT-kernel-decay}
    is satisfied 
    then \eqref{eq:small-jump-control-fdd} holds for any  $\epsilon, \theta>0$. 
\end{corollary}

The proof of this corollary is a simple computation, which can be found in Section \ref{sec:small-jump-supplement}.

\begin{proof}[Proof of Theorem \ref{thm:small-jump-estimate}]
We have to show that under the assumptions of the theorem,    
    \begin{equation}
        \begin{split}\label{eq:small-jump-control}
            \lim_{R\to \infty} \limsup_{n\to \infty} \, 
            &\Pb\Bigg( 
            \Bigg| 
            \sum_{j=1}^{n}\Biggl(\bigl(| X_j^{(R)}|/n^{1/\alpha}\bigr) ^p
            \Ind_{ \{|X_j^{(R)}|/n^{1/\alpha}  \leq \theta \}}
            -  \bigl(| X_j|/n^{1/\alpha}\bigr) ^p
            \Ind_{ \{|X_j|/n^{1/\alpha}  \leq \theta \}}
                       \\
            &-\Eb\bigg[
             \bigl(| X_j^{(R)}|/n^{1/\alpha}\bigr) ^p
            \Ind_{ \{|X_j^{(R)}|/n^{1/\alpha}  \leq \theta \}}
            -  \bigl(| X_j|/n^{1/\alpha}\bigr) ^p
            \Ind_{ \{|X_j|/n^{1/\alpha}  \leq \theta \}}
            \bigg] \Biggr)
            \Bigg| 
            > \epsilon \Bigg) 
            = 0.
        \end{split}
    \end{equation}
    We will do this through a sequence of steps.
    
    \textit{Step 1}.  We denote 
    $$
    Z_{j,d} = \int (f \Ind_{\phi^d(D)}) \circ \phi^j dM, \enspace j,d \in \Z,
    $$
   so that 
    $$
    X^{(R)}_j = \sum_{|d| \leq R} Z_{j,d}, \enspace j\in \Z, \, R\in \N\cup\{\infty\}.
    $$
  We note that $\{Z_{j,d}: j \in \Z\}$ is an i.i.d. sequence of $\SaS$
  random variables for any fixed $d\in \Z$ and that $\{Z_{j,d} :d \in
  \Z\}$ is an independent sequence for any fixed $j\in \Z$.  

We can normalize the positive summable sequence $\{\theta_d : d\in\bbz\}$ in the
theorem to sum up to $\theta$ above. Choose further $0<\eta<\theta$, 
set $\eta_d = \eta \theta_d/\theta, \ d\in \Z$, and define
events 
    \begin{align*}
        B^{(R)}_{j,n,\theta,\eta} =& 
        \bigcap_{|d|\leq R} \bigl\{ |Z_{j,d}| \leq n^{1/\alpha} \theta_d \bigr\}
        \ \bigcup 
        \bigcup_{|d| \leq R} \bigcap_{|d'| \leq R, \, d'\neq d} 
        \bigl\{|Z_{j,d}| > n^{1/\alpha} \theta_d,
        |Z_{j,d'}| \leq n^{1/\alpha} \eta_{d'} \bigr\} \\
 =:& A^{(1,R)}_{j,n,\theta,\eta}\cup A^{(2,R)}_{j,n,\theta,\eta}
    \end{align*}
    for  $R\in \N\cup \{\infty\}$, 
 $ j\in\Z, \, n\geq 1$.      
    In the remainder of this step, we confirm the validity of the
    ``single large jump'' intuition in the present situation and show
    that, for fixed $\theta, \eta$, 
    \begin{equation}\label{eq:SJC-Proof-1-high-probability}
        \lim_{n\to\infty} \sum_{j=1}^n 
        \Pb \left( \bigl(B^{(\infty)}_{j,n,\theta,\eta}\bigr)^c \right) = 0.
    \end{equation}
    
    Indeed, 
    $$
    \bigl(B^{(\infty)}_{j,n,\theta,\eta}\bigr)^c 
    = \bigcup_{d\neq d' \in \Z} \{ |Z_{j,d}| > n^{1/\alpha} \theta_d, \ |Z_{j,d'}| > n^{1/\alpha} \eta_{d'}\},
    $$
 so 
    $$
    \Pb\Bigl(\bigl(B^{(\infty)}_{j,n,\theta,\eta}\bigr)^c\Bigr) \leq
    \sum_{d\neq d' \in \Z} \, \Pb(  |Z_{0,d}| > n^{1/\alpha} \theta_d ) \Pb( |Z_{0,d'}| > n^{1/\alpha} \eta_{d'})
    $$
   by stationarity and independence over distinct $d$. We have $Z_{0,d} \eqd \|f_d\|_{\lp^\alpha} Z$ where $Z$ is a $\SAS$ random variable with unit scale and $f_d = f \Ind_{\phi^d(D)}$ for all $d$, so we can majorize the right side of the last line by
    \begin{equation}\label{eq:SJC-Proof-1-union-bound}
        \sum_{d\in \Z} 
        \P\left( |Z| > \| f_d\|_{\lp^\alpha}^{-1} n^{1/\alpha} \theta_d\right)
        \sum_{d\in \Z} 
        \P\left( |Z| > \| f_d\|_{\lp^\alpha}^{-1} n^{1/\alpha} \eta_d\right).
    \end{equation}
    Since for some constant $C\in (0,\infty)$, $|r|^\alpha \Pb(|Z|>
    |r|) \leq  C    $ for all $r>0$, we have
    $$
\sum_{j=1}^n 
        \Pb \left( \bigl(B^{(\infty)}_{j,n,\theta,\eta}\bigr)^c
        \right) \leq C^2  n^{-1}
     \left( \sum_{d\in \Z} \|f_d\|_{\lp^\alpha}^\alpha  \eta_d^{-\alpha} \right)^2.
    $$
    The series appearing in the right-hand side converges by
    \eqref{eq:kernel-decay-1}, so
    \eqref{eq:SJC-Proof-1-high-probability}  follows.

    \textit{Step 2}. 
   We can  write a telescoping sum 
    \begin{equation*}
      \begin{split}
        & \bigl(| X_j^{(R)}|/n^{1/\alpha}\bigr) ^p
        \Ind_{ \{|X_j^{(R)}|/n^{1/\alpha}  \leq \theta, \  B^{(R)}_{j,n,\theta,\eta}\}} 
             -  \bigl(| X_j|/n^{1/\alpha}\bigr) ^p
            \Ind_{ \{|X_j|/n^{1/\alpha}  \leq \theta, \  B^{(\infty)}_{j,n,\theta,\eta} \}}\\
        &=
        \sum_{T \geq R} \left( \bigl(| X_j^{(T)}|/n^{1/\alpha}\bigr) ^p
            \Ind_{ \{|X_j^{(T)}|/n^{1/\alpha}  \leq \theta, \  B^{(T)}_{j,n,\theta,\eta} \}}
            -  \bigl(| X_j^{(T+1)}|/n^{1/\alpha}\bigr) ^p
            \Ind_{ \{|X_j^{(T+1)}|/n^{1/\alpha}  \leq \theta, \
              B^{(T+1)}_{j,n,\theta,\eta} \}}\right), 
        \end{split}
      \end{equation*}
 with the series above a.s. convergent.
Note that for each $T$, the
    sequence (indexed by $j$) of the corresponding terms in the
    telescopic sum is finitely dependent. 
        Using the telescoping sum, we can majorize the probability
        appearing in \eqref{eq:small-jump-control} by the sum of the
        following two terms: 
    \begin{equation}
      \label{eq:SJC-Proof-2-U11}           
        \Pb \left( \left| \sum_{T\geq R} \sum_{j=1}^n 
             \Bigl(\big(  Y^{(T)}_{j,n,\theta,\eta} - \Eb
             Y^{(T)}_{j,n,\theta,\eta} \bigr)
- \big(  Y^{(T+1)}_{j,n,\theta,\eta} - \Eb
Y^{(T+1)}_{j,n,\theta,\eta}\bigr)\Bigr)\right| >\epsilon/2\right)
       \end{equation}   
    and 
    \begin{equation}
         \label{eq:SJC-Proof-2-U2}
            \Pb \left( \left| \sum_{j=1}^n 
            \big(  W^{(R)}_{j,n,\theta,\eta} - \Eb W^{(R)}_{j,n,\theta,\eta}    \big)
            \right|
            > \epsilon/2
            \right)
         \end{equation}
    with
    \begin{align*}
     Y^{(T)}_{j,n,\theta,\eta} =& \bigl(| X_j^{(T)}|/n^{1/\alpha}\bigr) ^p
            \Ind_{ \{|X_j^{(T)}|/n^{1/\alpha}  \leq \theta, \
              B^{(T)}_{j,n,\theta,\eta} \}}, 
  \end{align*}
  $$
  W^{(R)}_{j,n,\theta,\eta}     =       \bigl(| X_j^{(R)}|/n^{1/\alpha}\bigr) ^p
            \Ind_{ \{|X_j^{(R)}|/n^{1/\alpha}  \leq \theta\}\cap  (B^{(R)}_{j,n,\theta,\eta})^c}
-\bigl(| X_j|/n^{1/\alpha}\bigr) ^p
            \Ind_{ \{|X_j|/n^{1/\alpha}  \leq \theta\} \cap
              (B^{(\infty)}_{j,n,\theta,\eta})^c }. 
            $$
            
 Let  $\{\epsilon_j : j\in \N\}$ be the positive sequence in the
 theorem normalized to sum up to $\epsilon$ above.  Denoting also
 $$
  Y^{(i,T)}_{j,n,\theta,\eta} = \bigl(| X_j^{(T)}|/n^{1/\alpha}\bigr) ^p
            \Ind_{ \{|X_j^{(T)}|/n^{1/\alpha}  \leq \theta\} \cap 
              A^{(i,T)}_{j,n,\theta,\eta} }, \ i=1,2
$$
we can bound the probability in \eqref{eq:SJC-Proof-2-U11} by the
sum of the following two terms: 
    \begin{equation}
        \begin{split}\label{eq:SJC-Proof-2-U111}
            &\sum_{T\geq R}
  \Pb \left( \left|   \sum_{j=1}^n 
             \Bigl(\big(  Y^{(i,T)}_{j,n,\theta,\eta} - \Eb
             Y^{(i,T)}_{j,n,\theta,\eta} \bigr)
- \big(  Y^{(i,T+1)}_{j,n,\theta,\eta} - \Eb
Y^{(i,T+1)}_{j,n,\theta,\eta}\bigr)\Bigr)\right| >\epsilon_T/4\right),
\ i=1,2. 
         \end{split}
    \end{equation}
    It now suffices to show that the probability in
    \eqref{eq:SJC-Proof-2-U2} and both expressions in
    \eqref{eq:SJC-Proof-2-U111},   vanish as $n\to \infty$ and then
    $R\to \infty$. This will be done in the remaining steps. 

    \textit{Step 3}. Since $B^{(\infty)}_{j,n,\theta,\eta}\subseteq
    B^{(R)}_{j,n,\theta,\eta}$ for every $R$, to  show that
    \eqref{eq:SJC-Proof-2-U2} vanishes as $n\to \infty$ for all $R\in
    \N$, it  suffices to check that 
    $$
    \lim_{n\to \infty} \Eb\bigg[ 
    \sum_{j=1}^n \Bigl(\big| X_j^{(R)}\big|/n^{1/\alpha} \Bigr)^p 
    \Ind_{\{ |X_j^{(R)}| \leq n^{1/\alpha} \theta, \, (B^{(\infty)}_{j,n,\theta,\eta})^c \}} 
    \bigg]
    = 0
    $$
    for all $R\in \N\cup \{\infty\}$. However, for any such $R$, the
    expectation above does noot exceed 
    $$
    \theta^p \sum_{j=1}^n \Pb\bigl( (B^{(\infty)}_{j,n,\theta,\eta})^c\bigr),
    $$
    which vanishes as $n\to \infty$ by \eqref{eq:SJC-Proof-1-high-probability}, as required.

    \textit{Step 4}. To handle \eqref{eq:SJC-Proof-2-U111}, it is
    enough to estimate the following two quantities for $i=1$ and
    $i=2$: 
      \begin{equation}
        \begin{split}\label{eq:SJC-Proof-2-U111'}
            \sum_{T\geq R}
            &\Pb\Bigg( \Bigg| \sum_{j=1}^n 
               \big|X_{j}^{(T)}/n^{1/\alpha}\big|^p \Ind_{ \{|X_j^{(T)}|/n^{1/\alpha}  \leq \theta\} }\
            \Ind_{   A^{(i,T)}_{j,n,\theta,\eta} \triangle   A^{(i,T+1)}_{j,n,\theta,\eta} } \\
                      -
            &\Eb\Bigl[
 \big|X_{j}^{(T)}/n^{1/\alpha}\big|^p \Ind_{
   \{|X_j^{(T)}|/n^{1/\alpha}  \leq \theta\} } 
            \Ind_{   A^{(i,T)}_{j,n,\theta,\eta} \triangle   A^{(i,T+1)}_{j,n,\theta,\eta} } 
            \Bigr]
            \Bigg|
            > \epsilon_T/8
            \Bigg)
        \end{split}
    \end{equation}
    and 
    \begin{equation}
        \begin{split}\label{eq:SJC-Proof-4-U111''}
            &\sum_{T\geq R}
            \Pb\Bigg( \Bigg| \sum_{j=1}^n 
               \big( \big| X_j^{(T)}/n^{1/\alpha}\big|^p \Ind_{ \{|X_j^{(T)}|/n^{1/\alpha}  \leq \theta\} }- \big| X_j^{(T+1)}/n^{1/\alpha}\big|^p \Ind_{ \{|X_j^{(T+1)}|/n^{1/\alpha}  \leq \theta\} }
                  \big) 
            \Ind_{  A^{(i,T+1)}_{j,n,\theta,\eta} }\\ 
            -&
            \Eb\bigg[
              \big( \big| X_j^{(T)}/n^{1/\alpha}\big|^p \Ind_{ \{|X_j^{(T)}|/n^{1/\alpha}  \leq \theta\} }- \big| X_j^{(T+1)}/n^{1/\alpha}\big|^p \Ind_{ \{|X_j^{(T+1)}|/n^{1/\alpha}  \leq \theta\} }
                  \big) 
            \Ind_{   A^{(i,T+1)}_{j,n,\theta,\eta} }
            \bigg]
            \Bigg|
            > \epsilon_T/8
            \Bigg).
        \end{split}
      \end{equation}
    In this step we consider the case  $i=1$. By the
    Chebyshev inequality, the expression in \eqref{eq:SJC-Proof-2-U111'} is bounded by 
    \begin{equation}
        \begin{split}\label{eq:SJC-Proof-4-U111'-Chebyshev}
            128\sum_{T\geq R} \, \sum_{1\leq j\leq j'\leq
              (j+2T+2)\wedge n} \epsilon_T^{-2}\, 
            \Cov\big(
            &  W^{(i,T)}_j,W^{(i,T)}_{j'}            \big)
        \end{split}
      \end{equation}
      with $i=1$, where
      $$
      W_j^{(i,T)} = \big|X_{j}^{(T)}/n^{1/\alpha}\big|^p \Ind_{ \{|X_j^{(T)}|/n^{1/\alpha}  \leq \theta\} }
      \Ind_{ A^{(i,T)}_{j,n,\theta,\eta}  \triangle A^{(i,T+1)}_{j,n,\theta,\eta}  },
      $$
      $i=1,2$. 
    Here, we have used the $(2T+2)$-dependence of the sequence
    $\{(Z_{j,d} : |d| \leq T+1) : j\in \Z\}$. Since $\Cov(W_1,W_2)
    \leq (\Eb W_1^2)^{1/2}(\Eb W_2^2)^{1/2}$ for bounded random variables 
    $W_1$ and $W_2$,
    we can majorize each covariance in 
    \eqref{eq:SJC-Proof-4-U111'-Chebyshev} by 
    \begin{equation*}
        \begin{split}
        \prod_{l=j,j'}
            &\Eb\Big[
            \big| X^{(T)}_l/n^{1/\alpha}\big|^{2p} 
            \Ind_{ \bigcap_{|d|\leq T} 
            \{ |Z_{l,d}|  \leq n^{1/\alpha} \theta_d, \,
                        |Z_{l,T+1}| > n^{1/\alpha}
                        \theta_{T+1}\ \text{or} \  |Z_{l,-(T+1)}|> n^{1/\alpha}
                        \theta_{-(T+1)}
            \}   }
            \Big]^{1/2}\\
      \leq &            \Eb\Big[
            \big| X^{(T)}_0/n^{1/\alpha}\big|^{2p} 
            \Ind_{ \bigcap_{|d|\leq T} 
            \{ |Z_{0,d}|  \leq n^{1/\alpha} \theta_d
            \}}
            \Big]\sum_{|d|=T+1}
        \Pb\big(
              |Z_{0,d}|  > n^{1/\alpha} \theta_{d}\bigr)  
        \big).
   \end{split}
    \end{equation*}
Overall,  omitting constants depending only on $\alpha$ and $p$, 
each probability in \eqref{eq:SJC-Proof-2-U111'} does
not exceed 
    \begin{equation*}
        \begin{split}
            &\bigl( 
            n/\epsilon_T
            \bigr)^2 \Eb\bigg[ 
            \big|  X_{0}^{(T)}/n^{1/\alpha} \big|^{2p}
            \Ind_{ \left\{ | |X_)^{(T)}| \leq n^{1/\alpha} \sum_{|d|\leq T} \theta_d \right\} }  
            \bigg]
            \sum_{|d|=T+1}
        \Pb\big(
              |Z_{0,d}|  > n^{1/\alpha} \theta_{d}\bigr)  
                  \end{split}
                \end{equation*}
                By  Lemma \ref{lem:Karamata-asymptotics}, the limsup
                of of the sum in \eqref{eq:SJC-Proof-2-U111'} 
                does not exceed, again up to a constant, 
    $$
 \| f\|_{\lp^{\alpha}(m)}^\alpha 
    \theta^{2p-\alpha}     \sum_{T\geq R} \epsilon_T^{-2}\sum_{|d| =T+1}\theta_d^{-\alpha}
       \int_{\phi^d(D)} |f|^\alpha dm. 
    $$
    The series converges with $R=1$ by \eqref{eq:kernel-decay-1}, so the whole expression vanishes as  $R\to\infty$.

    We now turn to estimating the sum in   \eqref{eq:SJC-Proof-4-U111''}.
 Once again, we use the Chebyshev inequality to bound that expression,
 up to a multiplicative constant,  by 
    \begin{align}
        \label{eq:SJC-Proof-4-triangle-ineq}
            &\sum_{T\geq R} 
                       \sum_{1\leq j \leq j' \leq (2T+2+j) \wedge n} \epsilon_T^{-2}
            \Cov\big( V_j^{(T)}, V_{j'}^{(T)}\bigr) 
            \\
   \notag  \leq& \sum_{T\geq R} 
                       \sum_{1\leq j \leq j' \leq (2T+2+j)\wedge n}
                       \epsilon_T^{-2} \bigl\{\E\bigl[(
                 V_j^{(T)})^2\bigr]\E\bigl[(V_{j'}^{(T)})^2\bigr]\bigr\}^{1/2}\leq
                 \sum_{T\geq R} \epsilon_T^{-2}nT \E\bigl[(
                 V_0^{(T)})^2\bigr], 
       \end{align}
    using stationarity. Here, 
    $$
    V_j^{(T)} =   \big( \big| X_j^{(T)}/n^{1/\alpha}\big|^p \Ind_{ \{|X_j^{(T)}|/n^{1/\alpha}  \leq \theta\} }- \big| X_j^{(T+1)}/n^{1/\alpha}\big|^p \Ind_{ \{|X_j^{(T+1)}|/n^{1/\alpha}  \leq \theta\} }
                  \big) 
                  \Ind_{  A^{(1,T+1)}_{j,n,\theta,\eta} }.
$$                  
    
    By the mean value theorem,  
    \begin{align*}
      \Big|  \big| X_j^{(T)} \big|^p - \big| X_j^{(T+1)} \big|^p\Big|
      \leq p\bigl( \big| X_j^{(T)} \big| \vee \big| X_j^{(T+1)}
      \big|\bigr)^{p-1}  \left| \sum_{|d| = T+1} Z_{j,d}\right|,
       \end{align*}
       so that, up to a multiplicative constant, 
\begin{align}       \label{eq:SJC-Proof-4-MVT-bounds}
&\Big|\big| X_j^{(T)} \big|^p \Ind_{ \{|X_j^{(T)}|/n^{1/\alpha}
  \leq \theta\} }- \big| X_j^{(T+1)} \big|^p \Ind_{ \{|X_j^{(T+1)}|/n^{1/\alpha}  \leq \theta\} }
                  \Big| \\
\notag \leq&\bigl( \big| X_j^{(T)} \big| \vee \big| X_j^{(T+1)}
      \big|\bigr)^{p-1}  \left| \sum_{|d| = T+1} Z_{j,d}\right| \Ind_{ \{|X_j^{(T)}|/n^{1/\alpha}
  \leq \theta, \, |X_j^{(T+1)}|/n^{1/\alpha}  \leq\theta\} } \\
\notag +& \big| X_j^{(T)} \big|^p \Ind_{ \{|X_j^{(T)}|/n^{1/\alpha}
          \leq \theta, \, |X_j^{(T+1)}|/n^{1/\alpha}  >\theta\} }
          + \big| X_j^{(T+1)} \big|^p \Ind_{ \{|X_j^{(T)}|/n^{1/\alpha}
          > \theta, \, |X_j^{(T+1)}|/n^{1/\alpha}  \leq \theta\} }.
\end{align}
This bound leads to the corresponding upper bound of the expression in
the right-hand side of \eqref{eq:SJC-Proof-4-triangle-ineq},
consisting of 3 terms, which we will denote by $S_{i,n}^{(R)}, \,
i=1,2,3$. Let $1/\alpha<r<1$ be close enough to 1 so that 
  $2(p-1)/(1-r)>\alpha$. 
Using  H\"older's inequality with $p_1=1/(1-r)$ and $p_2=1/r$, we have 
for some constant $C$, 
    \begin{equation*} 
        \begin{split} 
            S_{1,n}^{(R)}\leq C\sum_{T\geq R} \epsilon_T^{-2} n 
            T n^{-2p/\alpha}
            &             \E\bigg[ 
             \bigl(\big| X_0^{(T)} \big| \vee \big| X_0^{(T+1)}
      \big| \bigr) ^{2(p-1)/(1-r)}
            \Ind_{ \{|X_0^{(T)}|/n^{1/\alpha}
  \leq \theta, \, |X_0^{(T+1)}|/n^{1/\alpha}  \leq\theta\} }
                        \bigg]^{1-r}
            \\
            \sum_{|d|=T+1}
            &\E\bigg[ 
            | Z_{0,d}|^{2/r} 
            \Ind_{\{|Z_{0,d}| \leq n^{1/\alpha} \theta_d\}}
            \bigg]^{r}  .
        \end{split}
    \end{equation*}
      By Lemma
    \ref{lem:Karamata-asymptotics}, up to a multiplicative constant,
    this can be further bounded by 
    \begin{equation*}
        \begin{split}
                       &\sum_{T\geq R} \sum_{|d| = T+1}
            \epsilon_T^{-2}T \theta^{2(p-1) -\alpha(1-r)} \|f
              \|_{\lp^\alpha(m)}^{\alpha(1-r)}\theta_d^{2-\alpha r}
             \left( 
             \int_{\phi^d(D)} |f|^\alpha d m
            \right)^{ r}. 
                     \end{split}
    \end{equation*}
    The series with $R=1$ converges by \eqref{eq:kernel-decay-1a} and
    the fact that $r>1/\alpha$, so 
    the whole expression vanishes by taking $R\to\infty$.

    Similarly, by Lemma \ref{lem:Karamata-asymptotics}, with a
    changing     multiplicative constant,
    \begin{align*}
  S_{2,n}^{(R)}\leq& C\sum_{T\geq R} \epsilon_T^{-2} n 
            T n^{-2p/\alpha}  \E \Bigl[ \big|  X_0^{(T)} \big|^{2p} 
            \Ind_{ \{|X_0^{(T)}|/n^{1/\alpha}
          \leq \theta, \, |X_0^{(T+1)}|/n^{1/\alpha}  >\theta, \,
                               |Z_{0,d}| \leq \theta_d n^{1/\alpha}, \, |d|=T+1 \}} \Bigr]\\
\leq&C\sum_{T\geq R} \epsilon_T^{-2} T\E \bigl(
      |Z_{0,T+1}|+|Z_{0,-(T+1)}|\bigr)  = C\sum_{T\geq R} \epsilon_T^{-2} T\sum_{|d| =T+1}
       \left(\int_{\phi^{d}(D)} |f|^\alpha dm\right)^{1/\alpha}.
          \end{align*}
    The series with $R=1$ converges by \eqref{eq:kernel-decay-1a}, so
    the whole expression vanishes by taking $R\to\infty$, and the term
    $S_{3,n}^{(R)}$ can be bounded in a similar way.

    \textit{Step 5}.
    We will now estimate  \eqref{eq:SJC-Proof-2-U111'} and
    \eqref{eq:SJC-Proof-4-U111''}  with $i=2$. We procedure is similar
    to that in Step 4. For \eqref{eq:SJC-Proof-2-U111'} we need to
    bound     \eqref{eq:SJC-Proof-4-U111'-Chebyshev} with $i=2$. Since 
      $$
    A^{(2,T)}_{j,n,\theta,\eta} \triangle A^{(2,T+1)}_{j,n,\theta,\eta} \subseteq \bigcup_{|d| = T+1} 
    \left\{ 
    |Z_{j,d}| > n^{1/\alpha} \eta(d)    \right\},
  $$
  the same argument as in Step 4 shows that the expression in
  \eqref{eq:SJC-Proof-4-U111'-Chebyshev} with $i=2$ vanishes as
  $n\to\infty$ and then $R\to\infty$. 
       
    It now only remains to estimate  \eqref{eq:SJC-Proof-4-U111''}
    with $i=2$. Using the same sequence of bounds as in Step 4, we use
    \eqref{eq:SJC-Proof-4-MVT-bounds} to reduce the problem to
    estimating 3 terms. The last two terms are the same as in the case
    $i=1$. For the term $S_{1,n}^{(R)}$ the only difference with the
    case $i=1$ is that the bound $|Z_{0,d}| \leq n^{1/\alpha}
    \theta_d$ for $|d|=T+1$ is no longer available. Instead, by the
    triangle inequality, the event $\{|X_0^{(T)}|/n^{1/\alpha}
  \leq \theta, \, |X_0^{(T+1)}|/n^{1/\alpha}  \leq\theta\}$ implies a
  weaker bound $\left| \sum_{|d|=T+1}Z_{0,d}\right| \leq n^{1/\alpha}
    (2\theta)$.  By Lemma
    \ref{lem:Karamata-asymptotics}, up to a multiplicative constant,
    this can be further bounded by 
    \begin{equation*}
        \begin{split}
                       &\sum_{T\geq R} \sum_{|d| = T+1}
            \epsilon_T^{-2}T \theta^{2(p-1) -\alpha(1-r)} \|f
              \|_{\lp^\alpha(m)}^{\alpha(1-r)}(2\theta)^{2-\alpha r}
             \left( 
             \int_{\phi^d(D)} |f|^\alpha d m
            \right)^{r}. 
                     \end{split}
                   \end{equation*}
Once again,  by \eqref{eq:kernel-decay-1a} and
    the fact that $r>1/\alpha$ this expression vanishes when
    $R\to\infty$.  This completes the proof. 
\end{proof}

Putting together the above results gives us the following conclusion.

\begin{corollary}\label{cor:Slutsky-Estimate-Remove-Truncation}
    Suppose $1<p<\alpha<2p$. Let $\{\xi_n:n\in\N\}$ be as in
    \eqref{eq:pth-power-process} and, for $R\in \N$, let 
$\{\xi^{(R)}: n\in \N\}$ be as in
\eqref{eq:pth-power-process-truncated}. If
\eqref{eq:FCLT-HT-kernel-decay} holds for some $q>\max(4+\alpha,
4\alpha)$, then for any integers $0=t_0<t_1 < \cdots < t_k$ and $k\in
\N$,  
    $$
    \lim_{R\to\infty} \limsup_{n\to\infty}
    \Pb\bigg(
    \sum_{i=1}^k
    \bigg|\xi_{n}(t_i) - \xi_{n}(t_{i-1}) 
    - 
    \big( \xi_n^{(R)}(t_{i}) - \xi_n^{(R)}(t_{i-1})
    \big)
    \bigg| > \epsilon
    \bigg)
    = 0.
    $$
\end{corollary}

\begin{remark}
{\rm 
The estimates obtained in this section apply to the  for $p$-sums of
the processes we are considering. However, it is clear that the same
estimates  will also hold for certain other functionals of the sample
paths, such as those obtained by replacing the power function $|\cdot
|^p$ with its truncations $(\cdot)_+^p$ and $(\cdot)^p_-$.
}
\end{remark}

\begin{remark}\label{rem:vanishing-small-values}
  {\rm
It is clear from comparison of Lemma \ref{lem:large-jump-estimate}
and Theorem \ref{thm:small-jump-estimate} that ``controlling the small
jumps'' may be harder than ``controlling the large jumps''. This is a
known phenomenon in the literature on  heavy-tailed stationary
processes. For example,  Assumption 8.3.2 in \cite{kulik:soulier:2020}
assumes this problem away by working with with  processes 
$\{Y_n:n\in\N\}$ such that 
\begin{equation}
    \begin{split}\label{eq:VSV-EVT}
        \lim_{\theta \downarrow 0} \limsup_{n\to \infty}
        \Pb\Bigg(
        \bigg|
        \sum_{j=1}^n 
        a_n^{-1} Y_j
        \Ind_{\left\{ a_n^{-1} Y_j \leq \theta \right\}}
        - 
        \Eb[
        a_n^{-1} Y_j
        \Ind_{\left\{ a_n^{-1} Y_j \leq \theta \right\}}
        ]
        \bigg|
        >\epsilon
        \Bigg)
        =0
    \end{split}
\end{equation}
for all $\epsilon>0$ and an appropriate scaling sequence
$\{a_n:n\in\N\}$.  This condition is known to be particularly hard to
check when $\{Y_n:n\in\N\}$ is regularly varying with index $\rho \in
[1,2)$. This occurs in our setting when $\alpha \in [p,2p)$ for $Y_j
= |X_j|^p$ and $a_n = n^{p/\alpha}$. 

A common way to establish \eqref{eq:VSV-EVT} is to assume strong
mixing with a sufficiently quick decay of the uniform correlation
coefficients,
which was done for instance in Lemma 4.8 in
\cite{tyran-kaminska:2010b} and Remark 5.3 in
\cite{buritica:mikosch:winterberger:2023}. Such strong mixing
assumptions are not natural in our context, and, apart from the
trivial cases (such as assuming that the kernel $f$ is non-zero only
on finitely many translates of the wandering set $D$), it is not clear  
what restrictions this imposes on the spectral data in
\eqref{eq:LC-integral-rep}.

For comparison, in this paper, we have established the asymptotic
negligibility of the small values in the underlying $\SAS$ process
under explicit conditions on the integrals of $|f|^\alpha$ of the
kernel $f$ over translates of the set $D=W\times (0,1)$.

}
\end{remark}

\subsection{Proof of the Functional Limit Theorem}\label{sec:proof-FLT-intermediate-p}

The following proposition establishes convergence of the
finite-dimensional distributions in  \eqref{eq:FCLT-HT}.

\begin{prop}\label{prop:FCLT-fdd-Heavy-Tailed}
If $1< p< \alpha<2p$ and if there is a constant $q> \max(4+\alpha,
4\alpha)$ such that \eqref{eq:FCLT-HT-kernel-decay} holds, then
\eqref{eq:FCLT-HT} holds in the sense of convergence of the
finite-dimensional distributions. Moreover, the constant $ C_{\alpha,
  p,f }$ in \eqref{eq:FCLT-limiting-constant-1} is finite. 
\end{prop}

\begin{proof}
It suffices  to show that for any $k\geq 1$ and integer times
$0=t_0<t_1<\dots< t_k$, 
\begin{equation}\label{eq:FCLT-HT-fdd-diff-2}
    \left( 
    \xi_n(t_i) - \xi_n(t_{i-1}) : i=1,\dots,k
    \right)
    \implies
    ( C_{\alpha,p,f} Y_{i}: i=1, \dots,k )
\end{equation}
as $n\to \infty$, where $Y_1, \dots, Y_k$ are positive stable random
variables,  
$$
Y_{i} = Y_{\alpha/p}(t_i) - Y_{\alpha/p}(t_{i-1})
\sim S_{\alpha/p}( \sigma_{\alpha,p}(t_i - t_{i-1})^{p/\alpha},1,0), \
i=1,\ldots, k, 
$$
with $\sigma_{\alpha,p}$ as in \eqref{e:sigma.ap}. 
If we replace each random variable $X_j$ in
\eqref{eq:FCLT-HT-fdd-diff-2} with its truncation $X_j^{(R)}$, then by
Theorem 3.1 in \cite{davis:hsing:1995} and  Lemma 4.8 in 
\cite{tyran-kaminska:2010b}, a statement analogous to
\eqref{eq:FCLT-HT-fdd-diff-2} holds, with   $C_{\alpha,p,f}$ replaced by 
$$
C^{(R)}_{\alpha,p,f} = C_\alpha \int_{W\times (0,1)} 
    \bigg( \sum_{j\in \Z} |f^{(R)}(v,u-j)|^p \bigg)^{\alpha/p} m(dv\times du).
$$
Therefore, by  Theorem 4.2 in \cite{billingsley:1968}, we need only
show that $C^{(R)}_{\alpha,p,f}\to C_{\alpha,p,f}$ as $R\to\infty$ and 
\begin{equation*}\label{eq:Slutsky-Estimate-Remove-Truncation}
    \lim_{R\to\infty} \limsup_{n\to\infty}
    \Pb\bigg(
    \sum_{i=1}^k
    \bigg|\xi_{n}(t_i) - \xi_{n}(t_{i-1}) 
    - 
    \big( \xi_n^{(R)}(t_{i}) - \xi_n^{(R)}(t_{i-1})
    \big)
    \bigg| > \epsilon
    \bigg)
    = 0,
\end{equation*}
where $\{\xi_n^{(R)}: n\in \N\}$ is given in
\eqref{eq:pth-power-process-truncated} as $R\to\infty$. The latter
claim, however, is  in Corollary
\ref{cor:Slutsky-Estimate-Remove-Truncation}, while
$C^{(R)}_{\alpha,p,f}\to C_{\alpha,p,f}$ follows from the monotone
convergence theorem.  Finally, to show that $C_{\alpha,p,f}$ is
finite, note that by Lemma 3.3.1 in \cite{kwapien:woyczynski:1992}, 
\begin{align*}
    C_{\alpha,p,f}^{1/\alpha} 
         &\leq C_\alpha^{1/\alpha}\Bigg( \sum_{j\in \Z} \bigg( \int_{\phi^j(D)} |f|^\alpha dm\bigg)^{p/\alpha} \Bigg)^{1/p}.
\end{align*}
This last expression is finite by \eqref{eq:FCLT-HT-kernel-decay}.
\end{proof}

We now finish the proof of  the functional limit theorem
\eqref{eq:FCLT-HT} in the case $\alpha\in (p,2p)$ by establishing the
required tightness. 

\begin{proof}[Proof of Theorem \ref{thm:FCLT-Heavy-Tailed} for $\alpha\in(p,2p)$]
    Consider the following the $D([0,1])$-valued random variables
    $$
    \xi^{\pm}_n = 
    \left( 
    n^{-p/\alpha} \sum_{j=1}^{\lfloor nt \rfloor} 
    \left( (X_j)^p_{\pm} - \Eb[ (X_j)_{\pm}^p] \right)
    : t\in [0,1]
    \right), 
    $$
    $n\in \N$. Since the function $f$ has a constant sign, the
    argument leading to Proposition 
    \ref{prop:FCLT-fdd-Heavy-Tailed} shows that  
    $$
     (\xi^+_n, \xi^-_n) \stackrel{f.d.d.}{\to} C_{\alpha,p,f} \bigl( Y^{+}_{\alpha/p},Y^{-}_{\alpha/p}\bigr)
    $$
    as $n\to\infty$, where $Y^{+}_{\alpha/p} = \big(
    (Y^+_{\alpha/p}(t),: t\in [0,1]\big)$ and $Y^{-}_{\alpha/p} = \big(
    (Y^-_{\alpha/p}(t),: t\in [0,1]\big)$ are independent positive 
    $\alpha/p$-stable L\'evy processes with
     $$
    Y_{\alpha/p}^\pm(1) \sim S_{\alpha/p}(\sigma_{\alpha,p}/2,1,0),  
    $$
and $\sigma_{\alpha,p}$ defined by \eqref{e:sigma.ap}. Using once
again the fact that  $f$ has constant sign, we deduce by Lemma
\ref{lem:association}  that $\{(X_j)_{\pm}^p: j\in \N\}$ are
associated sequences. Therefore, by Theorem 1 in
\cite{louhichi:rio:2011}, both sequences  $\{\xi^\pm_n : n\in \N\}$
are tight in the $M_1$-topology on $D([0,1])$, and so the sequence
$\{(\xi^+_n, \xi^-_n) : n\in \N\}$ is a tight sequence of $D([0,1])
\times D([0,1])$-valued random variables, when each copy of $D[0,1]$
is equipped with the $M_1$-topology. 

By   Theorem
12.7.3 in \cite{whitt:2002},   addition on
$D([0,1])$ endowed with the $M_1$ topology is continuous on pairs
$(x,y) \in D([0,1]) \times D([0,1])$ that do not have common
discontinuities. Since the probability that two independent  L\'evy
processes have common points of discontinuity is zero,
\eqref{eq:FCLT-HT} follows from the continuous mapping theorem. 
\end{proof}

\section{Proof of Theorem \ref{thm:FCLT-Heavy-Tailed} 
in the case $\alpha>2p$ }\label{sec:small-p}

\subsection{Preliminary Estimates}
As in the case $p<\alpha<2p$, we will use a  truncation argument.  In
this section, we will obtain estimates needed to control the error
introduced by a truncation.  For the remainder of this section we will
assume that  $f \Ind_D \neq 0$ mod $m$ for $D= W\times (0,1)$. This
introduces no loss of generality. Indeed, since $f \neq 0$ mod $m$,
there is $d\in \Z$ such that $f \Ind_{\phi^d(D)} \neq 0$ mod
$m$. Replacing $f$ by $f\circ \phi^d$ then satisfies the assumption
without changing any of  the quantities appearing in
Theorem \ref{thm:FCLT-Light-Tailed}. 

In the case $p<\alpha/2$ the appropriate  $\ell^p$ partial sum process
associated with the truncated $\SAS$ process is 
\begin{equation}\label{eq:small-pth-power-process-truncated}
    \xi^{(R)}_n(t) = n^{-1/2} \sum_{j=1}^{\lfloor nt \rfloor} \left(
      |X^{(R)}_j|^p - \Eb[ |X^{(R)}_j|^p] \right), \enspace t\in [0,1].
\end{equation}
When $R=\infty$  this reduces to the process in
\eqref{eq:pth-power-process}.

\begin{prop}\label{prop:covariation-estimate}
  Suppose that \eqref{eq:finite-covariation} holds. Then for  every
  $\epsilon>0$, 
    \begin{equation}\label{eq:small-p-uniform-approximation}
        \lim_{R\to \infty} \limsup_{n\to \infty} \Pb( \Vert
    \xi_{n}^{(R)}  - \xi_{n} 
    \Vert_{\infty} > \epsilon) = 0.
    \end{equation}
\end{prop}

The proof uses a covariance estimate   that extends
Theorem 2.1 in \cite{pipiras:taqqu:abry:2007} to suitable powers of
$\SAS$ random variables.

\begin{lemma}\label{lem:Pipiras-covariance-estimate}
    If $\int_E |f|^{\alpha/2} |f\circ \phi^k|^{\alpha/2} dm \to 0$ as
    $k\to \infty$, then for some $0<C<\infty$ we have 
    \begin{equation}\label{eq:Pipiras-covariance-estimate}
        \Big|\Cov(\big|X_0^{(R)}\big|^p, \big|X_k^{(R')}\big|^p) \Big| 
     \leq C
    \int_E |f|^{\alpha/2} |f\circ\phi^k|^{\alpha/2} dm
    \end{equation}
    for all $R,R'\in \N \cup \{\infty\}$ and $k\in \N$.
\end{lemma}

\begin{proof}
    We begin with a somewhat more general estimate. Let $M$ be the 
    $\SAS$     random measure in \eqref{eq:proto-spectral-rep} and let
    $f,g \in \lp^\alpha(m)$ be such that
    \begin{equation} \label{e:norm.bounds}
   a\leq \|f\|_{\lp^\alpha}, \|g\|_{\lp^\alpha} \leq b \ \ \ \text{for some $0<a\leq b<\infty$.}
 \end{equation}
  Then $X = \int_E f\,  dM$ and $Y= \int_E
    g\, dM$ are  $\SAS$ random variables. Assuming that $f$ and $g$
    are linearly independent in $\lp^\alpha(m)$, the densities 
$f_{X,Y}$, $f_X$, and $f_Y$ all exist. As $p<\alpha/2$, 
    \begin{equation}\label{eq:covariance-Fubini}
        \Cov(|X|^p, |Y|^p) = \int |xy|^p (f_{X,Y}(x,y) - f_X(x) f_Y(y)) dxdy
    \end{equation}
    is well-defined. Since $p\in (0,1)$, we can write for some $a_p\in
    (0,\infty)$, 
 \begin{equation*} 
        |x|^p = a_p^{-1} \int_\R (1-\exp(iux)) |u|^{-1-p} du
    \end{equation*}
(it is (5.11) in  
    \cite{basse-oconnor:lachieze-rey:podgorski:2017}). Therefore, 
     \begin{align} \label{e:express.cov}
        &\Cov(|X|^p, |Y|^p) \\
      \notag  = &a_p^{-2} \int_{\R^2}  \int_{\R^2} (1- \exp(iux)) (1-\exp(ivy)) |uv|^{-1-p} (f_{X,Y}(x,y) - f_X(x) f_Y(y)) dx  dy du  dv \\
   \notag     = &a_p^{-2} \int_{\R^2} |uv|^{-1-p}  \left(\int_{\R^2} \exp\{i (ux + vy) \} (f_{X,Y}(x,y) - f_X(x) f_Y(y)) dx  dy\right) du dv \\
 \notag       = &a_p^{-2} \int_{\R^2} |uv|^{-1-p}  U_{X,Y}(u,v) du  dv,
    \end{align}
    where $(x,y) \mapsto U_{X,Y}(x,y) := \Fc[(X,Y)](x,y) - \Fc[X](x)
    \Fc[Y](y)$ is the difference of the joint characteristic function
    of $(X,Y)$ and  the product of the marginal characteristic
    functions of $X$ and $Y$.   We can therefore estimate $|\Cov(|X|^p,
    |Y|^p)|$ by estimating the quantity 
    \begin{equation}\label{eq:covariance-fourier}
        \left|\int_{\R^2} |uv|^{-1-p}  U_{X,Y}(u,v) du  dv\right|.
      \end{equation}
    By symmetry,  it suffices to estimate the integral in
    \eqref{eq:covariance-fourier} over the domain
    $(0,\infty)\times\R$. We estimate it over the quadrant
    $(0,\infty)^2$; the second quadrant is similar. As in
    \cite{pipiras:taqqu:abry:2007},    
we do this by estimating the integrals over the domains $(0,1)^2$,
$(0,1) \times (1,\infty)$, $(1,\infty) \times (0,1)$, and
$(1,\infty)^2$ separately. We  use the notation $[f,g]_2 = \int_E
|f|^{\alpha/2} |g|^{\alpha/2} dm$. Note that, since $f$ and $g$ are
linearly independent, 
     \begin{equation}\label{eq:not-collinear}
    C_{f,g} :=     \frac{[f,g]_2}{\Vert
      f\Vert_{\lp^\alpha(m)}^{\alpha/2} \Vert
      g\Vert_{\lp^\alpha(m)}^{\alpha/2} } < 1. 
    \end{equation}

    By (3.4) in  in  \cite{pipiras:taqqu:abry:2007}, we can estimate the integral over $(0,1)^2$:
    \begin{align}
       \left| \int_{(0,1)^2} |uv|^{-1-p} U_{X,Y}(u,v) dx dy \right|
        &\leq 2[f,g]_2 \int_{(0,1)^2} (uv)^{\alpha/2-p-1} du dv :=
          C_1[f,g]_2. 
         \label{eq:integral(0,1)(0,1)}
    \end{align}

    By (3.5) in  \cite{pipiras:taqqu:abry:2007}  we have 
    \begin{align*}
        &\left|\int_{(0,1)\times (1,\infty)} |uv|^{-1-p} U_{X,Y}(u,v) du  dv\right| \\
        &\leq 2[f,g]_2 \int_0^1 u^{\alpha/2-p-1} \int_1^\infty v^{\alpha/2-p-1} 
        \exp\{ -(u^{\alpha/2} \Vert f \Vert_{\lp^\alpha(m)}^{\alpha/2}
          - v^{\alpha/2} \Vert g\Vert_{\lp^\alpha(m)}^{\alpha/2} )^2\}
          dv du.
    \end{align*}
Splitting the integral over $v$ into the regions $\{v\leq
2u\|g\|_{\lp^\alpha}/\|f\|_{\lp^\alpha} \}$ and 
$\{v>2u \|g\|_{\lp^\alpha}/\|f\|_{\lp^\alpha} \}$ and using \eqref{e:norm.bounds}, we see
that
\begin{equation} \label{eq:integral(0,1)x(1,infty)}
\left|\int_{(0,1)\times (1,\infty)} |uv|^{-1-p} U_{X,Y}(u,v) du  dv\right|
\leq  C_2[f,g]_2,
\end{equation}
with the constant depending on $a,b$ in
\eqref{e:norm.bounds}. Similarly, 
\begin{equation} \label{eq:integral(1,infty)x(0,1)}
\left| \int_{(1,\infty)\times (0,1)} |uv|^{-1-p} U_{X,Y}(u,v) du  dv\right|
\leq  C_3[f,g]_2,
\end{equation}
     Finally, by (3.6) in  \cite{pipiras:taqqu:abry:2007} and
     \eqref{eq:not-collinear}, 
    \begin{align*}
        &\left| \int_{(1,\infty)^2} |uv|^{-1-p} U_{X,Y}(u,v) du  dv \right|\\
        &\leq 
        2[f,g]_2 \int_{(1,\infty)^2} (uv)^{\alpha/2-p-1} 
        \exp\{-2 ( \Vert f\Vert_{\lp^\alpha(m)} ^{\alpha/2} \Vert g\Vert_{\lp^\alpha(m)}^{\alpha/2} -[f,g]_2) |uv|^{\alpha/2}\} dudv \\
        &= 
        2[f,g]_2 \int_{(1,\infty)^2} (uv)^{\alpha/2-p-1} 
        \exp\{-2(1-C_{f,g})  \Vert f\Vert_{\lp^\alpha(m)} ^{\alpha/2} \Vert g\Vert_{\lp^\alpha(m)}^{\alpha/2}  |uv|^{\alpha/2}\} dudv.
    \end{align*}
    Since $xy\geq (x+y)/2$ for $x,y\geq 1$ we see that
    \begin{equation} \label{eq:integral(1,infty(1,infty)}
    \left| \int_{(1,\infty)^2} |uv|^{-1-p} U_{X,Y}(u,v) du  dv \right|
    \leq  C_4[f,g]_2,
    \end{equation}
       where the constant depends on $a,b,C_{f,g}$ and is increasing
       in $C_{f,g}$.     
    Summing the bounds in \eqref{eq:integral(0,1)(0,1)},
    \eqref{eq:integral(0,1)x(1,infty)},
    \eqref{eq:integral(1,infty)x(0,1)}, and
    \eqref{eq:integral(1,infty(1,infty)}, and observing that the same
    bounds are valid for the second quadrant, we see that  
    \begin{equation}\label{eq:proto-covariance-estimate}
      \left|  \int_{\R^2} |uv|^{-1-p}  U_{X,Y}(u,v) du dv\right| 
        \leq C        [f,g]_2
    \end{equation}
    for a finite positive constant $C$ that depends on $a,b,C_{f,g}$ and is increasing
       in $C_{f,g}$.   

    We now show \eqref{eq:Pipiras-covariance-estimate}. The functions
    $f^{(R)}$ and $f^{(R')}\circ \phi^k$ are linearly independent. Since $\Vert
    f^{(R)}\Vert_{\lp^\alpha(m)} \geq \Vert f \Ind_D
    \Vert_{\lp^\alpha(m)}$ for all $R \in \N \cup \{\infty\}$ and  
    $    [f, f\circ \phi^k]_2 \to 0    $
    as $k\to \infty$ by assumption,   
    $$
    \sup_{R,R' \in \N \cup \{\infty\}} 
    \frac{[f^{(R)}, f^{(R')} \circ\phi^k]_2}{\Vert f^{(R)}\Vert_{\lp^\alpha(m)}^{\alpha/2} \Vert f^{(R')} \Vert_{\lp^\alpha(m)}^{\alpha/2} } 
    \leq  
    \frac{[f, f \circ\phi^k]_2}{\Vert f \Ind_D\Vert_{\lp^\alpha(m)}^\alpha  } 
    \to 0 \enspace \text{as } k \to \infty, 
    $$
    and we can pick $K\in \N$ and a constant $C \in (0,1)$ such that
    $$
    \sup_{k \geq K} \sup_{R,R' \in \N \cup \{\infty\}} 
    \frac{[f^{(R)}, f^{(R')} \circ\phi^k]_2}{\Vert f^{(R)}\Vert_{\lp^\alpha(m)}^{\alpha/2} \Vert f^{(R')} \Vert_{\lp^\alpha(m)}^{\alpha/2} } < C.
    $$
    The constant $C$ is an upper bound on $C_{f,g}$ in
    \eqref{eq:not-collinear}. Furthermore, the function
    $f^{(R)}$ satisfies \eqref{e:norm.bounds} with 
    $a=\Vert f \Ind_D\Vert_{\lp^\alpha(m)}$ and 
    $b= \Vert f\Vert_{\lp^\alpha(m)}$ for all
    $R \in \N \cup \{\infty\}$. Therefore,
    \eqref{eq:Pipiras-covariance-estimate} follows from
    \eqref{eq:proto-covariance-estimate}.    
\end{proof}

The following statement, though not needed for a proof of Proposition
\ref{prop:covariation-estimate}, is needed for the proof of of Theorem
\ref{thm:FCLT-Heavy-Tailed}. It may also be of independent interest. 

\begin{lemma} \label{l:cov.nonneg}
Let $M$ be the 
    $\SAS$ random measure in \eqref{eq:proto-spectral-rep}. For $f,g \in \lp^\alpha(m)$, let $X = \int_E f\,  dM$ and $Y= \int_E g\, dM$ be jointly $\SAS$ random variables. Then for any $0<p<\alpha/2$, $\Cov(|X|^p, |Y|^p)\geq 0$.
    \end{lemma}
    \begin{proof}
      We use \eqref{e:express.cov}. By symmetry, it is enough to prove that
      \begin{equation} \label{e:symm.U}
     U_{X,Y}(u,v)+U_{X,Y}(u,-v)\geq 0 \ \ \text{for all} \ \ u,v\in\R.
\end{equation}
However, we have
\begin{align*}
\frac{U_{X,Y}(u,v)+U_{X,Y}(u,-v)}{2} 
=& \frac{\exp\bigl\{
  -\int_E|uf+vg|^\alpha dm\bigr\}+\exp\bigl\{
  -\int_E|uf-vg|^\alpha dm\bigr\}}{2} \\
 -& \exp\bigl\{ -\bigl(|v|^\alpha
  \|f\|_{L^\alpha(m)}^\alpha + |u|^\alpha
  \|g\|_{L^\alpha(m)}^\alpha\bigr) \bigr\},
\end{align*}
and by convexity 
\begin{align*}
&\frac{\exp\bigl\{
  -\int_E|uf+vg|^\alpha dm\bigr\}+\exp\bigl\{
  -\int_E|uf-vg|^\alpha dm\bigr\}}{2}\\
  \geq &\exp\left\{- \frac{\int_E|uf+vg|^\alpha dm +
         \int_E|uf-vg|^\alpha dm}{2}\right\}\\
= &\exp\left\{- \int_E \frac{\bigl((uf+vg)^2\bigr)^{\alpha/2} +
  \bigl((uf-vg)^2\bigr)^{\alpha/2}}{2} dm \right\}\\
\geq &\exp\left\{- \int_E \left( \frac{(uf+vg)^2  +
   (uf-vg)^2}{2}\right)^{\alpha/2} dm \right\}\\
\geq &\exp\bigl\{ -\bigl(|v|^\alpha
  \|f\|_{L^\alpha(m)}^\alpha + |u|^\alpha
  \|g\|_{L^\alpha(m)}^\alpha\bigr) \bigr\},
\end{align*}
proving \eqref{e:symm.U}.
   \end{proof}

\begin{proof}[Proof of Proposition \ref{prop:covariation-estimate}]
    For    $k=1,\ldots, n$ and $R\in \N$ denote 
    \begin{align*}
        S^{(R)}_{k,n} &= n^{-1/2} \sum_{j=1}^k \bigl(|X_j^{(R)}|^p -
                        |X_j|^p - \Eb\bigl[|X_j^{(R)}|^p -
                        |X_j|^p\bigr]\bigr) =:   \sum_{j=1}^k
                        \zeta^{(R)}_{j,n},
    \end{align*}
 so
    $$
    \max_{k=0, \dots, n} \big|S^{(R)}_{k,n}\big| = \Vert \xi^{(R)}_n - \xi_n\Vert_\infty.
    $$
  Fix $0<\beta<1$. By stationarity and concavity we have  for any
  $0\leq i\leq j\leq n$, 
    \begin{align*}
        &\Eb\left[ \big|S^{(R)}_{j,n} - S^{(R)}_{i,n}\big|^2 \right] 
        = \Eb \left[ \big|S^{(R)}_{j-i,n}\big|^2 \right] \\
           &\leq \Var\bigl( |X^{(R)}_0|^p - |X_0|^p\bigr) + 2 \sum_{l=1}^{j-i}  \big|\Cov\bigl( |X^{(R)}_0|^p - |X_0|^p, |X^{(R)}_l|^p - |X_l|^p\bigr)\big| \\
        &\leq 
        \bigg(\Bigl(\Var\bigl( |X^{(R)}_0|^p -
          |X_0|^p\bigr)\Bigr)^{\beta} + 2 \sum_{l=1}^{j-i}
          \Big|\Cov\bigl( |X^{(R)}_0|^p - |X_0|^p, |X^{(R)}_l|^p -
          |X_l|^p\bigr)\Big|^\beta \bigg)^{1/\beta}. 
    \end{align*}
With the notation 
    \begin{align*}
    &u^{(R)}_{1,n} =  \Bigl(\Var\bigl( |X^{(R)}_0|^p -
          |X_0|^p\bigr)\Bigr)^{\beta} + 2 \Big|\Cov\bigl(
      |X^{(R)}_0|^p - |X_0|^p, |X^{(R)}_1|^p -
      |X_1|^p\bigr)\Big|^\beta, \\
      &u^{(R)}_{l,n}  = 2 \Big|\Cov\bigl( |X^{(R)}_0|^p - |X_0|^p,
        |X^{(R)}_l|^p - |X_l|^p\bigr)\Big|^\beta, \enspace l\geq 2, 
    \end{align*}
   the sequence 
    $\{\zeta^{(R)}_{j,n}: j\in \N\}$ satisfies, therefore, the bound 
    \begin{equation}\label{eq:stationary-moment-estimate}
        \Eb\left[ \left| \sum_{l=i+1}^j \zeta^{(R)}_{l,n}  \right|^2 \right] 
        \leq \left( \sum_{l=1}^{j-i} u^{(R)}_{l,n} \right)^{1/\beta},
        \enspace 0\leq i\leq j  \leq n. 
    \end{equation}
    
    By Theorem 12.2 in \cite{billingsley:1968}, for some
    $\beta$-dependent constant $C_\beta$, 
    $$
    \Pb\left( \max_{k=0, \dots, m} \left| \sum_{l=1}^k \zeta^{(R)}_{l,n}\right|
      \geq \epsilon \right)
    \leq C_\beta \epsilon^{-2} \left( \sum_{l=1}^m  u^{(R)}_{l,n} \right)^{1/\beta}
    $$
    for all $\epsilon>0$, $m,n\in \N$. That is, 
    \begin{align*}
   \notag     &\Pb( \Vert \xi^{(R)}_n - \xi_n\Vert_\infty > \epsilon) \\
        & \leq C_\beta \epsilon^{-2}  \bigg(\Bigl(\Var\bigl( |X^{(R)}_0|^p -
          |X_0|^p\bigr)\Bigr)^{\beta} + 2 \sum_{l=1}^{j-i}
          \Big|\Cov\bigl( |X^{(R)}_0|^p - |X_0|^p, |X^{(R)}_l|^p -
          |X_l|^p\bigr)\Big|^\beta \bigg)^{1/\beta}.
    \end{align*}
    for all $n\in \N$ and $\epsilon>0$. By
    \eqref{eq:finite-covariation}, we may use Lemma
    \ref{lem:Pipiras-covariance-estimate}, so for some constant $C$, 
    $$
      \Big|\Cov\bigl( |X^{(R)}_0|^p - |X_0|^p, |X^{(R)}_l|^p -
          |X_l|^p\bigr)\Big|^\beta \leq C 
    \left( \int_E |f|^{\alpha/2} |f \circ \phi^l|^{\alpha/2} dm \right)^{\beta}
    $$
    for all $l\in \N_0$ and $R\in \N$.  For every $l$,  
     $\big|X^{(R)}_l\big|^p \to \big|X_l\big|^p$ in both $\lp^1(\Pb)$ and $\lp^2(\Pb)$
     as $R\to \infty$, so 
    $$
     \Cov\bigl( |X^{(R)}_0|^p - |X_0|^p, |X^{(R)}_l|^p - |X_l|^p\bigr)\to 0.
     $$
    Choosing $0<\beta<1$ satisfying \eqref{eq:finite-covariation}
    and appealing to the dominated convergence theorem proves
    \eqref{eq:small-p-uniform-approximation}. 
\end{proof}

\subsection{Proof of the Functional Limit Theorem}\label{sec:proof-FLT-small-p}

\begin{proof}[Proof of Theorem \ref{thm:FCLT-Light-Tailed}]
    By Lemma \ref{lem:m-dependent-stationary}, for any $R\in \N_0$,
    the sequence 
    $\{X^{(R)}_n: n\in \Z\} \subseteq \lp^2(\Pb)$ is
    stationary and its uniform correlation coefficients are summable,
    so by Theorem 4.4.1 in \cite{whitt:2002} the process $\xi_n^{(R)}$
     in \eqref{eq:small-pth-power-process-truncated} satisfies 
     $$
     \xi^{(R)}_n \implies \sigma^{(R)} B
     $$
     as $n\to \infty$, weakly in $D([0,1])$ equipped with the $J_1$
    topology, where  
     $$
     \sigma^{(R)} = \left( \Var\bigl(\big|X_0^{(R)}\big|^p\bigr) + 2\sum_{k=1}^{2R+1} \Cov\bigl(\big|X_0^{(R)}\big|^p, \big|X_k^{(R)}\big|^p\bigr)   \right)^{1/2}.
     $$
By Proposition \ref{prop:covariation-estimate} and Theorem 4.2 in
\cite{billingsley:1968}, it only remains to show that, as
$R\to\infty$, 
$  \sigma^{(R)} \to \sigma$ as in Theorem
\ref{thm:FCLT-Light-Tailed}; note that the latter is positive by Lemma
\ref{l:cov.nonneg}. However, by Lemma
\ref{lem:Pipiras-covariance-estimate} for all $R\in \N
\cup\{\infty\}$, 
    $$
 \Cov\bigl(\big|X_0^{(R)}\big|^p, \big|X_k^{(R)}\big|^p\bigr)   \leq C \int_{W\times \R} |f|^{\alpha/2} |f\circ \phi^k|^{\alpha/2} dm
    $$
    for all $k\in\N$, and the right-hand side is summable by
    \eqref{eq:finite-covariation}. Since $|X_k^{(R)}|^p \to |X_k|^p$
    in both $\lp^1(\Pb)$ and $\lp^2(\Pb)$ as $R\to \infty$ for all
    $k\in \N_0$ we can use the dominated convergence theorem to
    conclude that $\sigma^{(R)} \to \sigma <\infty$. This  completes the proof. 
\end{proof}

The functional limit theorem established in Theorem
\ref{thm:FCLT-Light-Tailed} 
is related to several existing results in the literature. For
instance, Theorem 6.1 of  \cite{pipiras:taqqu:abry:2007}    applies to
functions upper bounded by power functions $K=|\cdot|^p$ with
$p<\alpha/2$ (and satisfying other conditions) and gives a
one-dimensional convergence $\xi_n(1) \implies N(0,\sigma)$ 
as $n\to\infty$ under more restrictive conditions than those of Theorem
\ref{thm:FCLT-Light-Tailed}.  This difference in conditions is largely
due to a difference in how the truncation argument is handled. In
\cite{pipiras:taqqu:abry:2007}  the 
 truncation is performed at the level of the function $K$,
 decomposing it into a bounded  function (for which prior central
 limit theorems have been  established under causality (the kernel $f$
 satisfies $f(w,u)=0$ for $u<0$); 
cf. \cite{hsing:1999, pipiras:taqqu:2003}) and a remainder term. In
our work, the truncation is  performed at the level of the kernel,
which enabled us to make use  of the more classical invariance
principle under strong mixing  conditions. In both cases
Fourier-analytic estimates were used to control the remainder, and in
our case more refined estimates are available in Lemma
\ref{lem:Pipiras-covariance-estimate}.

\begin{remark}\label{rem:small-p-decay-optimality}
  {\rm
    The argument in Proposition \ref{prop:covariation-estimate} shows
    that convergence in finite-dimensional distribution in
    \eqref{eq:FCLT-LT} holds under a weaker assumption, saying  that 
    \eqref{eq:finite-covariation} holds for $\beta=1$, as mentioned in
    Remark \ref{rem:fdd-finite-covariation}. Are our conditions close
    to being optimal?  We will not answer this question in this paper,
    but we point out the following. 
 The results of  \cite{basse-oconnor:lachieze-rey:podgorski:2017}
 include limit theorems for  power variation functionals (a related
 group of functionals to our case) of
 continuous-time moving averages  driven by $\SAS$ random measures in
 the ``small $p$'' regime. The statements in parts (i) and (ii) of
 Theorem 1.2 in that paper exhibit a boundary between Gaussian and
 non-Gaussian limits, related to the boundary
 of $q=2$ in the condition \eqref{eq:FCLT-HT-kernel-decay}, 
 which is sufficient
 for  \eqref{eq:finite-covariation}; see Remark \ref{rem:fdd-finite-covariation}. 
We leave
 a verification of whether
 or not this makes the value of $q=2$ boundary for a Gaussian
 central limit  theorem in our case as well to future work. 
    }
\end{remark}

\section{Proof of  Corollary \ref{cor:lp-limit-theory}}\label{sec:proof-lp-functionals}
We now prove the functional limit theorem for the $\ell^p$
functionals.

\begin{proof}[Proof of Corollary \ref{cor:lp-limit-theory}]
    Suppose first that $\alpha < p$. By Theorem
    \ref{thm:FCLT-Heavy-Tailed} and Skorokhod's representation
    theorem, on some probability space there are $D([0,1])$-valued random elements
    $\xi_n' \eqd \xi_n$ and $Y_{\alpha/p}' \eqd Y_{\alpha/p}$   such that
    $
    \xi_n' \to C_{\alpha,p,f} Y_{\alpha/p}'
    $
    almost surely in the $M_1$ topology. Since all the random elements
    involved are non-decreasing, the continuity and the monotonicity of the
    mapping $(\cdot)^{1/p}$ allows us to apply Theorem 13.2.3 in \cite{whitt:2002} gives us
    $    (\xi_n')^{1/p} \to C_{\alpha,p,f}^{1/p} (Y_{\alpha/p}')^{1/p}   $
    almost surely, proving the corollary in this case.

    Suppose now that $\alpha \in (p,2p) \cup (2p,\infty)$.  Define a
    modification of the process $\xi_n$ in \eqref{eq:pth-power-process} using a
    continuous centering by 
    $$
    \widetilde{\xi}_n(t) = b_{n,\alpha,p} \bigg( (\sum_{j=1}^{\lfloor
      nt\rfloor} |X_j|^p) - nt \Eb[|X_1|^p] \bigg), \enspace
    t\in[0,1]. 
    $$
    Note that 
    $$
    \| \xi_n - \widetilde{\xi}_n \|_\infty \leq b_{n,\alpha,p} \Eb[|X_1|^p] \to 0
    $$
    as $n\to\infty$, so that  using Theorem
    \ref{thm:FCLT-Heavy-Tailed} in the case that $\alpha\in(p,2p)$ and
    Theorem \ref{thm:FCLT-Light-Tailed} in the case $\alpha>2p$ we see
    that 
      \begin{equation}\label{eq:FCLT-HT-continuous-centering}
        ( \widetilde{\xi}_n(t) : t\in [0,1]) \implies (C_{\alpha,p,f} Y_{\alpha/p}(t) : t\in [0,1])
    \end{equation}
    $M_1$-weakly  when $\alpha\in (p,2p)$ and
    \begin{equation}\label{eq:FCLT-LT-continuous-centering}
        ( \widetilde{\xi}_n(t) : t\in [0,1]) \implies (\sigma B(t) : t\in [0,1])
    \end{equation}
    $J_1$-weakly  when $\alpha>2p$. By the Skorohod embedding theorem,
    we may assume that in both cases the convergence is the almost
    sure convergence on some probability space. Let us denote by the
    same letter,     $L=(L(t), \, t\in [0,1])$, the random element of
    $D([0,1])$ appearing in the limits in
    \eqref{eq:FCLT-HT-continuous-centering} and
    \eqref{eq:FCLT-LT-continuous-centering}. Write
    \begin{align*}
\Xi_n(t) = &a_{n,\alpha,p}
    \left(  \bigg(\sum_{j=1}^{\lfloor nt\rfloor} |X_j|^p \bigg)^{1/p}
             -  (nt \Eb[|X_1|^p])^{1/p}
    \right) \\
=  &a_{n,\alpha,p}
    \left(  \sum_{j=1}^{\lfloor nt\rfloor} |X_j|^p   -  nt
     \Eb[|X_1|^p]\right)\left(
     \frac1p (nt \Eb[|X_1|^p])^{1/p-1}\right)\\
+ &a_{n,\alpha,p} R_n(t) = \widetilde{\xi}_n(t)  
    p^{-1}(t \Eb[|X_1|^p])^{1/p-1} + a_{n,\alpha,p} R_n(t), \ \ t\in [0,1],
   \end{align*}
where $R_n = (R_n(t):  t\in [0,1])$ is an element of $D([0,1])$
satisfying for  $t\in [0,1]$, 
\begin{equation} \label{e:bound.error}
|R_n(t)| \leq \left|  \sum_{j=1}^{\lfloor nt\rfloor} |X_j|^p   -  nt
     \Eb[|X_1|^p]\right| p^{-1}(p^{-1}-1)\max\left(
     \sum_{j=1}^{\lfloor nt\rfloor} |X_j|^p, nt
     \Eb[|X_1|^p]\right)^{1/p-2}. 
\end{equation} 
In terms of random elements of $D([0,1])$,
\begin{equation} \label{e:random.elem}
\Xi_n= \widetilde{\xi}_n g +a_{n,\alpha,p} R_n,
\end{equation}
where $g$ is the deterministic power  function $g(t) =p^{-1}(t
\Eb[|X_1|^p])^{1/p-1}, \, t\in [0,1]$. By  \eqref{eq:FCLT-HT-continuous-centering} and
    \eqref{eq:FCLT-LT-continuous-centering}, $ \widetilde{\xi}_n\to L$
    a.s. in the appropriate topology. Therefore, $ \widetilde{\xi}_ng\to Lg$
    a.s. in the same topology. Next,
    \begin{align*}
      a_{n,\alpha,p} \|R_n\|_\infty \leq
      \|\widetilde{\xi}_n\|_\infty\, 
      p^{-1}(p^{-1}-1)\bigl( a_{n,\alpha,p}/b_{n,\alpha,p}\bigr)
\sup_{0\leq t\leq 1}\max\left(
     \sum_{j=1}^{\lfloor nt\rfloor} |X_j|^p, nt
     \Eb[|X_1|^p]\right)^{1/p-2}. 
   \end{align*}
Since $ \widetilde{\xi}_n\to L$     a.s., and the supremum functional
is continuous in both $J_1$ and $M_1$ topologies, we see that, with
probability 1, $\sup_n \|\widetilde{\xi}_n\|_\infty<\infty$. This, in
turns, implies that
$$
\sup_n \frac 1n\sup_{0\leq t\leq 1}\max\left(
     \sum_{j=1}^{\lfloor nt\rfloor} |X_j|^p, nt
     \Eb[|X_1|^p]\right) <\infty \ \ \text{a.s..}
$$
Since $a_{n,\alpha,p}/b_{n,\alpha,p} = n^{1-1/p}$, we conclude that
$a_{n,\alpha,p} \|R_n\|_\infty \to 0$ a.s.. By \eqref{e:random.elem}
this implies that $\Xi_n\to Lg$ in the topology appropriate to the
case under consideration. This completes the proof of the corollary. 

 \end{proof}

\begin{appendix}
  \section{Karamata Estimates}

The following estimates are well-known to experts and easily follow
from the regular variation of the tail of a $\SAS$ random
variable. We use them frequently, so we include them here for reference.

\begin{lemma}\label{lem:Karamata-asymptotics}
    Let $Z$ be a $\SAS$ random variable with scale parameter $\sigma>0$. If $p<\alpha$ and $q>\alpha$, then the following hold:
    \begin{align*}
        \Eb[ |Z|^p \Ind\{|Z|>t\}] &\sim C_\alpha  \frac{\alpha}{\alpha-p} \sigma^\alpha t^{p-\alpha}  \text{ as } t\to \infty, \\
        \Eb[ |Z|^q \Ind\{ |Z| \leq t\} ] &\sim C_\alpha \frac{\alpha}{q - \alpha} \sigma^\alpha t^{q-\alpha} \text{ as } t\to \infty.
    \end{align*}
    Moreover,  for some constant $C>0$, for all
    large enough $t$ and $0<a(t)< t$,
    $$
\Eb[ |Z|^q \Ind\{t-a(t)\leq  |Z| \leq t\} ] \leq C\sigma^\alpha
t^{q-\alpha-1}a(t). 
    $$
 \end{lemma}
 
\section{Supplement to the Proof of Theorem \ref{thm:small-jump-estimate}}\label{sec:small-jump-supplement}

\begin{proof}[Proof of Corollary \ref{cor:small-jump-estimate-polynomial}]
 We only need to check that the conditions of Theorem
 \ref{thm:small-jump-estimate} are satisfied. For small $\eta>0$
 we choose 
     $$
    \epsilon_j =  \theta_{\pm j} = (1+j)^{-1-\eta}, \ j=0,1,\ldots. 
    $$
     It is elementary to check that, when $\eta$ is small enough, 
 \eqref{eq:kernel-decay-1} is
     satisfied because $q>4+\alpha$, and \eqref{eq:kernel-decay-1a} is
     satisfied because $q>4\alpha$. 
     \end{proof}

\end{appendix}

\section*{Statement on AI use}

No AI was used in this submission.


\begin{thebibliography}{29}
\expandafter\ifx\csname natexlab\endcsname\relax\def\natexlab#1{#1}\fi

\bibitem[Aaronson(1997)]{aaronson:1997}
{\sc J.~Aaronson} (1997): {\em An Introduction to Infinite Ergodic Theory\/},
  volume~50 of {\em Mathematical Surveys and Monographs\/}.
\newblock American Mathematical Society, Providence.

\bibitem[Avram and Taqqu(1992)]{avram:taqqu:1992}
{\sc F.~Avram {\rm and} M.~S. Taqqu} (1992): Weak convergence of sums of moving
  averages in the $\alpha$ -stable domain of attraction.
\newblock {\em The Annals of Probability\/} 20:483--503.

\bibitem[Bartkiewicz et~al.(2011)Bartkiewicz, Jakubowski, Mikosch and
  Winterberger]{bartkiewicz:jakubowski:mikosch:winterberger:2011}
{\sc K.~Bartkiewicz, A.~Jakubowski, T.~Mikosch {\rm and} O.~Winterberger}
  (2011): Stable limits for sums of dependent infinite variance random
  variables.
\newblock {\em Probability Theory and Related Fields\/} 150:337--372.

\bibitem[Basrak et~al.(2012)Basrak, Krizmani\'{c} and
  Segers]{basrak:krizmanic:segers:2012}
{\sc B.~Basrak, D.~Krizmani\'{c} {\rm and} J.~Segers} (2012): A functional
  limit theorem for dependent sequences with infinite variance stable limits.
\newblock {\em The Annals of Probability\/} 40:2008--2033.

\bibitem[Basse-O'Connor et~al.(2017)Basse-O'Connor, Lachi\'eze-Rey and
  Podgorski]{basse-oconnor:lachieze-rey:podgorski:2017}
{\sc A.~Basse-O'Connor, A.~Lachi\'eze-Rey {\rm and} M.~Podgorski} (2017): Power
  variation for a class of stationary increments L'evy driven moving averages.
\newblock {\em The Annals of Probability\/} 45:4477--4528.

\bibitem[Billingsley(1968)]{billingsley:1968}
{\sc P.~Billingsley} (1968): {\em Convergence of Probability Measures\/}.
\newblock Wiley, New York.

\bibitem[Billingsley(1999)]{billingsley:1999}
{\sc P.~Billingsley} (1999): {\em Convergence of Probability Measures\/}.
\newblock Wiley, New York, 2nd edition.

\bibitem[Buritica et~al.(2023)Buritica, Mikosch and
  Winterberger]{buritica:mikosch:winterberger:2023}
{\sc G.~Buritica, T.~Mikosch {\rm and} O.~Winterberger} (2023): Large
  deviations of $l^p$-blocks of regularly varying time series and applications
  to cluster inference.
\newblock {\em Stochastic Processes and their Applications\/} 161:68--101.

\bibitem[Davis and Hsing(1995)]{davis:hsing:1995}
{\sc R.~Davis {\rm and} T.~Hsing} (1995): Point processes for partial sum
  convergence for weakly dependent random variables with infinite variance.
\newblock {\em The Annals of Probability\/} 23:879--917.

\bibitem[Dobrushin and Major(1979)]{dobrushin:major:1979}
{\sc R.~Dobrushin {\rm and} P.~Major} (1979): Non-central limit theorems for
  non-linear functions of {G}aussian fields.
\newblock {\em Zeitschrift f\"ur Wahrscheinlichkeitstheorie und verwandte
  Gebiete\/} 50:27--52.

\bibitem[Hsing(1999)]{hsing:1999}
{\sc T.~Hsing} (1999): On the asymptotic distribution of partial sums of
  functionals of infinite-variance moving averages.
\newblock {\em The Annals of Probability\/} 27:1579--1599.

\bibitem[Kulik and Soulier(2020)]{kulik:soulier:2020}
{\sc R.~Kulik {\rm and} P.~Soulier} (2020): {\em Heavy-Tailed Time Series\/}.
\newblock Springer, New York.

\bibitem[Kwapie\'n and Woyczy\'nski(1992)]{kwapien:woyczynski:1992}
{\sc S.~Kwapie\'n {\rm and} N.~Woyczy\'nski} (1992): {\em Random Series and
  Stochastic Integrals: Single and Multiple\/}.
\newblock Birkh{\"a}user, Boston.

\bibitem[Lee et~al.(1990)Lee, Rachev and
  Samorodnitsky]{lee:rachev:samorodnitsky:1990}
{\sc M.-L. Lee, S.~Rachev {\rm and} G.~Samorodnitsky} (1990): Association of
  stable random variables.
\newblock {\em The Annals of Probability\/} 18:1759--1764.

\bibitem[Louhichi and Rio(2011)]{louhichi:rio:2011}
{\sc S.~Louhichi {\rm and} E.~Rio} (2011): Functional convergence to stable
  L\'evy motions for iterated random Lipschitz mappings.
\newblock {\em Electronic Journal of Probability\/} 16:2452--2480.

\bibitem[Pipiras and Taqqu(2003)]{pipiras:taqqu:2003}
{\sc V.~Pipiras {\rm and} M.~S. Taqqu} (2003): Central limit theorems for
  partial sums of bounded functionals of infinite-variance moving averages.
\newblock {\em Bernoulli\/} 9:833--855.

\bibitem[Pipiras et~al.(2007)Pipiras, Taqqu and Abry]{pipiras:taqqu:abry:2007}
{\sc V.~Pipiras, M.~S. Taqqu {\rm and} P.~Abry} (2007): Bounds for the
  covariance of functions of infinitely variance stable random variabls with
  applications to central limit theorems and wavelet-based estimation.
\newblock {\em Bernoulli\/} 13:1091--1123.

\bibitem[Resnick(1987)]{resnick:1987}
{\sc S.~Resnick} (1987): {\em Extreme Values, Regular Variation and Point
  Processes\/}.
\newblock Springer-Verlag, New York.

\bibitem[Resnick(2007)]{resnick:2007}
{\sc S.~Resnick} (2007): {\em Heavy-Tail Phenomena: Probabilistic and
  Statistical Modeling\/}.
\newblock Springer, New York.

\bibitem[Resnick and Samorodnitsky(2004)]{resnick:samorodnitsky:2004}
{\sc S.~Resnick {\rm and} G.~Samorodnitsky} (2004): Point processes associated
  with stationary stable processes.
\newblock {\em Stochastic Processes and Their Applications\/} 114:191--210.

\bibitem[Rosi\'nski(1995)]{rosinski:1995}
{\sc J.~Rosi\'nski} (1995): On the structure of stationary stable processes.
\newblock {\em The Annals of Probability\/} 23:1163--1187.

\bibitem[Samorodnitsky(2004)]{samorodnitsky:2004a}
{\sc G.~Samorodnitsky} (2004): Extreme value theory, ergodic theory, and the
  boundary between short memory and long memory for stationary stable
  processes.
\newblock {\em The Annals of Probability\/} 32:1438--1468.

\bibitem[Samorodnitsky(2016)]{samorodnitsky:2016}
{\sc G.~Samorodnitsky} (2016): {\em Stochastic Processes and Long Range
  Dependence\/}.
\newblock Springer, Cham, Switzerland.

\bibitem[Samorodnitsky and Stojanovic(2026+)]{samorodnitsky:stojanovic:2026+}
{\sc G.~Samorodnitsky {\rm and} F.~Stojanovic} (2026+): Limit theory of
  $\ell^p$ norms of stable processes driven by conservative flows.
\newblock In preparation.

\bibitem[Samorodnitsky and Taqqu(1994)]{samorodnitsky:taqqu:1994}
{\sc G.~Samorodnitsky {\rm and} M.~Taqqu} (1994): {\em {S}table
  {N}on-{G}aussian {R}andom {P}rocesses\/}.
\newblock Chapman and Hall, New York.

\bibitem[Taqqu(1975)]{taqqu:1975}
{\sc M.~Taqqu} (1975): Weak convergence to fractional {B}rownian motion and to
  the {R}osenblatt process.
\newblock {\em Zeitschrift f\"ur Wahrscheinlichkeitstheorie und verwandte
  Gebiete\/} 31:287--302.

\bibitem[Tyran-Kami\'{n}ska(2010{\natexlab{a}})]{tyran-kaminska:2010b}
{\sc M.~Tyran-Kami\'{n}ska} (2010{\natexlab{a}}): Convergence to L\'evy stable
  processes under some weak dependence conditions.
\newblock {\em Stochastic Processes and their Applications\/} 120:1629--1650.

\bibitem[Tyran-Kami\'{n}ska(2010{\natexlab{b}})]{tyran-kaminska:2010}
{\sc M.~Tyran-Kami\'{n}ska} (2010{\natexlab{b}}): Functional limit theorems for
  linear processes in the domain of attraction of stable laws.
\newblock {\em Statistics and Probability Letters\/} 31:975--981.

\bibitem[Whitt(2002)]{whitt:2002}
{\sc W.~Whitt} (2002): {\em Stochastic-Process Limits. An Introduction to
  Stochastic-Process Limits and Their Applications to Queues\/}.
\newblock Springer, New York.

\end{thebibliography}
\end{document}